\documentclass[12pt,reqno]{amsart}
\usepackage{amssymb}
\usepackage{tikz-cd}
\usepackage{mathrsfs,mathtools}
\usepackage{palatino}
\usepackage{bbm}
\usepackage{pictex}
\usepackage{amscd}
\usepackage{latexsym}
\usepackage{amssymb}
\usepackage{enumitem}
\usepackage{eucal}
\usepackage{MnSymbol}
\usepackage{verbatim}
\usepackage{tikz}
\usetikzlibrary{decorations.pathmorphing}
\usepackage{bbm}
\usepackage[numbers]{natbib}
\usepackage{amsfonts}
\usepackage{hyperref}
\hypersetup{colorlinks,linkcolor=blue,urlcolor=cyan,citecolor=blue}
\usepackage{pictex}
\usepackage{amscd}
\usepackage{latexsym}
\usepackage{amssymb}
\usepackage{eucal}
\usepackage{verbatim}

\newcommand{\CC}{\mathbb{C}}

\newcommand{\NN}{\mathbb{N}}

\numberwithin{equation}{section}
\newtheorem{Theorem}{Theorem}[section]
\newtheorem{Lemma}[Theorem]{Lemma}
\newtheorem{Corollary}[Theorem]{Corollary}
\newtheorem{Proposition}[Theorem]{Proposition}
\newtheorem{Remark}[Theorem]{Remark}

\theoremstyle{Theorem}

\newtheorem*{thm*}{Theorem}
\newtheorem*{thm**}{Corollary}
\newtheorem*{thm***}{Theorem B}
\theoremstyle{remark}

\newtheorem*{Definition}{Definition}

\numberwithin{equation}{section}

\begin{document}
\title[Combinatorics of Khovanov-Lee homology]{On the Combinatorics of Khovanov-Lee homology}
\author[P. Paul]{Pravakar Paul}
\address[P. Paul]{School of Arts and Sciences,
Ahmedabad University, Ahmedabad, India}
\email{pravakar.paul@ahduni.edu.in}
\date{\today}
\begin{abstract}
Following Bar-Natan and Morrison, we decategorify the Khovanov–Lee homology theory and introduce a combinatorial object, termed the "Lucas coloring," associated with a $4-$regular graph. We establish an explicit connection between the Lucas coloring and another combinatorial invariant, the interlace polynomial, likewise associated with a $4-$regular graph. Employing the interpretation of Alternating Sign Matrices in terms of Lucas colorings, we reformulate the celebrated alternating sign matrix theorem as a computation involving the interlace polynomial.
\end{abstract}
\maketitle

\section{Introduction}
Following Khovanov's seminal work on the categorification of the Jones polynomial \cite{MR1740682}, link homology theory in general has garnered considerable attention in the areas of geometric topology, algebraic geometry, combinatorics, and beyond. Subsequently, Eun Soo Lee constructed an algebraic perturbation of the Khovanov complex to produce a new link homology theory \cite{MR2173845}, known in the literature as Khovanov-Lee homology. Rasmussen used Khovanov-Lee homology to introduce an invariant called the  $s-$invariant of links, and employed it to construct a combinatorial proof of Milnor's conjecture on torus knots \cite{MR2729272}. Soon after Rasmussen's proof, Bar-Natan and Morrison provided a conceptual understanding of Lee's work using the Karoubi envelope of the cobordism category \cite{MR2253455}. In doing so, they introduced a two-colored theory and gave a remarkably simple argument for why the total dimension of Lee homology is $2^{n}$, where $n$ denotes the number of link components. Following their approach, in this paper we realize their work through a trace construction on the two-colored Temperley-Lieb algebra. Since our application lies primarily in combinatorics, we believe this makes it easier to understand Bar-Natan and Morrison's work without recourse to the language of link homology theory. In this process, we introduced a combinatorial object called a Lucas coloring, associated with a $4-$regular graph.

In a previous work, we defined the notion of Lucas coloring associated with a planar graph \cite{paul2025theorylucascoloring}. We showed that a natural statistic on the Lucas coloring of $G$ yields the enumeration of perfect matchings of a canonically constructed graph derived from $G$. As an application of our result, we obtained a nice formula for a lozenge tiling problem proposed by Ciucu and Krattenthaler \cite[Problem~1.5]{MR1940333}. When $G$ is $4-$regular, it was observed in the construction of Lucas coloring that the interlace polynomial is closely related to the Lucas coloring. In this paper, we make this connection concrete. As a byproduct of our construction, we reformulate the enumeration of alternating sign matrices as a computation involving the interlace polynomial. The main theorem of the paper is the following. 
\begin{Theorem}
    There exists a labeled Euler system $(F_{n}, C_n)$ whose labeled circuit partition generating function evaluated at $y=2$, yields the following equality 
    \[ \pi(F_n,C_n)(2)=  2 \cdot |A_{n}| \]
    where $|A_n|$ denotes the number of alternating sign matrices of order $n$. 
\end{Theorem}

\subsection*{Organization of the paper}
In Section \ref{Section-2} we introduce some notation and terminology that would be used throughout the paper. In Section \ref{section name -3} we decategorify Khovanov-Lee homology by constructing a trace on the two-colored Temperley-Lieb algebra. 
In Section \ref{Section-4} we introduce the combinatorial object called Lucas coloring associated with any $4-$regular planar graph. In Section \ref{Section 5} we review the interlace polynomial and its generalizations.  In Section \ref{Section 6} we review the alternating sign matrices and their realization using the Lucas coloring. In Section \ref{Section 7} we show how the enumeration of alternating sign matrices can be reformulated using the interlace polynomial. In Section \ref{section 8} we make some concluding remarks. 
\subsection*{Acknowledgment} I am grateful to my doctoral advisor, Benjamin Cooper, for suggesting the paper \cite{MR2253455} during my PhD studies. I would like to sincerely thank Professor Lorenzo Traldi for carefully reading the first draft of the paper and providing many valuable feedback which improved the readability of the draft. No AI was used to generate the mathematical ideas. I used Claude Sonnet 5.5 to correct the grammatical errors and editing.  




\section{Notations and terminology} \label{Section-2}
In this section we fix some notation and terminology.

\begin{itemize}
    \item $[n]$ shall denote the collection of first $n$ positive integers.  That is 
    \[ [n] := \{ 1,2, \ldots, n \} \]
    \item For finite sets $A,B$, we use the symbol $A^{B}$ to denote the collection of all functions from $B$ to $A$. That is 
    \[ A^{B} := \{ f| f: B \to A \}.  \]
\begin{figure}[h]
\includegraphics[width=12cm]{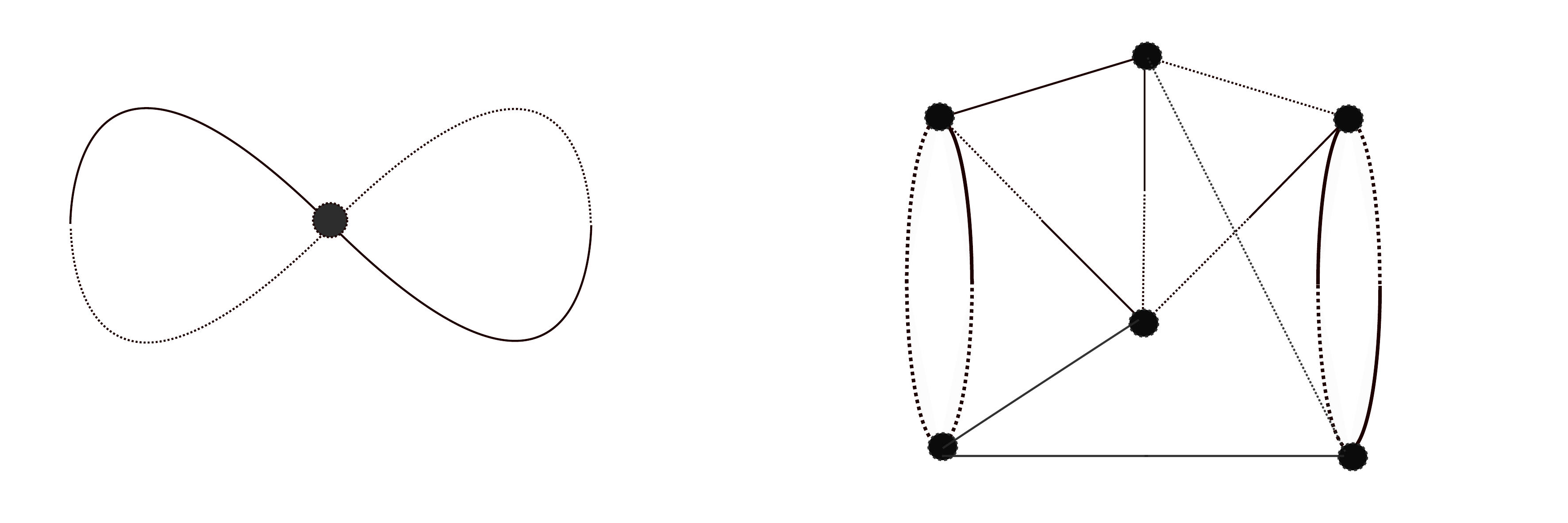}
\centering
\caption{Examples of Eulerian system}
\label{Euler_system}
\end{figure}
    \item Following the convention in \cite[Introduction]{MR2995724}, a graph $G$ consists of a finite set $V(G)$  and a finite set $E(G)$ of edges. Every edge is incident to one or two vertices. Thus, we allow $G$ to have a loop. Two distinct vertices are called neighbors if they share an edge between them. For a vertex $v \in  V(G)$, the set of neighbors of $v$ shall be denoted by $N_{G}(v)$. We shall think of an edge $e \in E(G)$ as consisting of two disjoint half-edges. We shall draw the half-edges either by a dotted or a continuous arc. The $degree$ of a vertex $v$ is the number of half-edges incident at $v$. Thus, a loop contributes $2$ in its $degree$. A graph is $k-$regular if the $degree$ of every vertex is $k$ for all vertices. We shall be mostly concerned with $4-$regular graphs in this paper. A circuit in a graph  is a sequence $v_1, h_1, h_{2}', v_2, \ldots, v_k, h_{k}, h_{k}', v_{k+1}=v_1$ such that for each $i$, $h_i$ and $h_{i}'$ are half-edges incident to $v_i$. A vertex may appear more than once on a circuit; however an edge may not appear more than once. An Eulerian circuit is a circuit that contains all the edges of the graph $G$.  

    It is well known that an arbitrary $4-$regular connected graph contains at least one Eulerian circuit. In this paper we shall be concerned with a pair $(G,C)$ where $G$ is a $4-$regular graph and $C$ is a chosen Eulerian circuit. Locally around each vertex exactly two of the incident half-edges will be dotted. We shall call $C$ an Eulerian system associated with $G$. Given a picture of a $4-$regular graph $G$ where the edges are indicated by the disjoint union of dotted or continuous half-edges, the Eulerian system can be read off as follows. Start with a vertex $v$ and a half-edge incident to $v$. We shall follow along the edge (using the other half-edge) until we reach the next vertex. If the incident half-edge is dotted then we shall use the other dotted half-edge to move to the next arc. If the incident half-edge is continuous then we shall use the other continuous half-edge to move to the next arc. For example, see Figure \ref{Euler_system}.
    \item In this paper, the (full) edges of a $4-$regular graph shall be colored using two colors: green and red. We shall use the letters $g$ and $n$ to denote the colors green and red respectively. 
    \item All algebras considered in this paper are associative over the field $\CC$.
    \item Let $A \subset B$ and $f: A \to C, g: B \to C$ be two functions with the same codomain $C$. In this paper, by $f=g$ we mean $f= g|_{B}$.  
\end{itemize}

\section{Decategorification of Khovanov-Lee homology}\label{section name -3}
\subsection{Braid group}
The braid group is defined using generators and relations as follows: 
\[ Br_{n} := \{ \sigma_1, \sigma_2, \ldots, \sigma_{n-1} | \sigma_i \sigma_{i-1} \sigma_i = \sigma_{i-1}\sigma_{i} \sigma_{i-1}, \text{ for all } 2 \leq i \leq n  \text{ and } \sigma_{i} \sigma_{j}= \sigma_{j} \sigma_{i} \text{ for all } |i-j| >1\}\]

\begin{center} 
\begin{tikzpicture}[scale=1, line width=1pt]

  \begin{scope}[xshift=0cm]
    \draw[thick, black] (-0.5,0) -- (-0.5,2);
    \draw[thick, black] (2.5,0) -- (2.5,2);

    \draw[thick] (0,0) -- (1,2);
    \draw[thick] (1,0) -- (0.6,0.8);
    \draw[thick] (0.4,1.2) -- (0,2);
    \node at (-0.45, -0.4) {\small $1$ };
    \node at (2.5, -0.4) {\small $n$}; 
    \node at (0,-0.4) {\small $i$};
    \node at (1,-0.4) {\small $i{+}1$};
    \node at (0.5,-1.1) {$\sigma_i$};

    \draw[thick] (-0.8,0) rectangle (2.8,2);
  \end{scope}

  \begin{scope}[xshift=4.5cm]
    \draw[thick, black] (-0.5,0) -- (-0.5,2);
    \draw[thick, black] (2.5,0) -- (2.5,2);

    \draw[thick] (1,0) -- (0,2);
    \draw[thick] (0,0) -- (0.4,0.8);
    \draw[thick] (0.6,1.2) -- (1,2);
    \node at (-0.45, -0.4) {\small $1$ };
    \node at (2.5, -0.4) {\small $n$}; 
    \node at (0,-0.4) {\small $i$};
    \node at (1,-0.4) {\small $i{+}1$};
    \node at (0.5,-1.1) {$\sigma_i^{-1}$};

    \draw[thick] (-0.8,0) rectangle (2.8,2);
  \end{scope}

  \begin{scope}[xshift=9cm]
    \draw[thick, black] (-0.5,0) -- (-0.5,2);
    \draw[thick] (0,0) -- (0,2);
    \draw[thick] (1,0) -- (1,2);
    \draw[thick, black] (2.5,0) -- (2.5,2);
    \node at (-0.45, -0.4) {\small $1$ };
    \node at (2.5, -0.4) {\small $n$}; 
    \node at (0,-0.4) {\small $i$};
    \node at (1,-0.4) {\small $i{+}1$};
    \node at (0.5,-1.1) {$\mathrm{id}$};

    \draw[thick] (-0.8,0) rectangle (2.8,2);
  \end{scope}

\end{tikzpicture}
\end{center}
Visually, the generators of the braid group correspond to isotopy classes of  $n$ strands in $\CC \times [0,1]$, as drawn above. The strands have $n$ boundary points pinned at $\CC \times0$ and $n$ boundary points pinned at $\CC \times 1$.  The group multiplication between $\sigma$  and $\mu$, written $\sigma \cdot \mu$, in $Br_{n}$ corresponds to identifying the boundary $\CC \times {1}$ of $\sigma$ with the boundary $\CC \times {0}$ of $\mu$  via a diffeomorphism that fixes the endpoints of the strands, $\sigma$  and $\mu$. We always read the diagram from bottom to top; that is, in $\sigma \cdot \mu$, the braid diagram of $\sigma$  appears below the braid diagram of $\mu$.
\subsection{Temperley-Lieb algebra} 
The Temperley-Lieb algebra $\{ TL_{n}^{\Delta} \}$ with parameter $\Delta \in \mathbb{C}^{*} $ is defined using generators and relations as follows. 
\[ TL_{n}^{\Delta} :=  \langle \tau_1, \tau_2, \ldots, \tau_{n-1} | \tau_{i}^2 = \Delta \tau_{i}, \tau_{i}\tau_{i \pm 1}\tau_{i}= \tau_{i} \text{ and } \tau_{i}\tau_{j}= \tau_{j}\tau_{i} \text{ for all } |i-j| >1   \rangle  \]

\begin{center}
\begin{tikzpicture}[scale=1, line width=1pt]

  \begin{scope}[xshift=0cm]
    \draw[thick, black] (-0.5,0) -- (-0.5,2);   
    \draw[thick, black] (2.5,0) -- (2.5,2);      

    \draw[thick] (0,0) .. controls (0,0.6) and (1,0.6) .. (1,0);
    \draw[thick] (0,2) .. controls (0,1.4) and (1,1.4) .. (1,2);

    \node at (0,-0.4) {\small $i$};
    \node at (1,-0.4) {\small $i{+}1$};
    \node at (0.5,-1.1) {$\tau_i$};

    \draw[thick] (-0.8,0) rectangle (2.8,2);
  \end{scope}

  \begin{scope}[xshift=4.5cm]
    \draw[thick, black] (-0.5,0) -- (-0.5,2);
    \draw[thick] (0,0) -- (0,2);
    \draw[thick] (1,0) -- (1,2);
    \draw[thick, black] (2.5,0) -- (2.5,2);

    \node at (0,-0.4) {\small $i$};
    \node at (1,-0.4) {\small $i{+}1$};
    \node at (0.5,-1.1) {$1$};

    \draw[thick] (-0.8,0) rectangle (2.8,2);
  \end{scope}

\end{tikzpicture}
\end{center} 
As before, it is convenient to represent the elements of $TL_{n}^{\Delta}$ pictorially: in this setting, an element of this algebra is a linear combination of $1-$dimensional submanifolds in $[0,1] \times [0,1]$ up to boundary-preserving isotopies. Each submanifold meets both the top and the bottom of the square in exactly $n$ points. The multiplication then corresponds to vertical stacking of the square. The elements $\tau_{i}$ and $1$ are drawn in the picture. The first relation tells us that we can get rid of a simple closed curve at the expense of $\Delta$. The second and third relations correspond to simple isotopy in the square. In this paper we shall be interested in $\Delta=2$. 
\subsubsection{Dimension of $TL_{n}^{ \Delta}$} 
It is well known \cite[Chapter~5]{MR2435235} that $TL_{n}^{ \Delta}$ is a finite-dimensional algebra over $\CC$ with dimension $C_{n}$  . Here $C_{n}$ denotes the Catalan number which is given by the explicit formula \[ C_{n} = \frac{1}{n+1} \binom{2n}{n}. \]
An explicit basis of $TL_{n}^{\Delta}$ is given by the crossing-less matchings of $2n$ points in $[0,1] \times [0,1]$ where $n$ points lie on the top and $n$ points lie on the bottom boundaries of the square. 

Next we define the two-colored version of $TL_{n}^{2}$ which is relevant for this work. 
\subsection{Two-colored Temperley-Lieb algebra} 
To introduce the algebra $tl_{n}^{2}$ rather than beginning with a presentation by generators and relations, we shall define it diagrammatically. Concretely, $tl_{n}^{2}$ has an explicit basis given by crossing-less matchings of $2n$ points in the square $[0,1]\times[0,1]$, with  $n$ points on the top boundary and  $n$ points on the bottom boundary, as before, and with each arc colored either green or red. The multiplication then corresponds to vertical stacking of the square with the following stipulations. 
\begin{itemize}
    \item Two-colored diagrams $\mu$ and $\tau$ can be multiplied to form $\mu \cdot \tau$ if and only if their colorings are compatible, that is, the arc attached to the $i-$th top boundary point of $\mu$ has the same color as the arc attached to the $i-$th bottom boundary point of $\tau$, for every $i$. Otherwise, the product is defined to be $0$. 
    \item We can remove a colored simple closed curve (red or green) from the diagram without any expense. 
\end{itemize}
\begin{figure}[h]
\includegraphics[width=7.5cm]{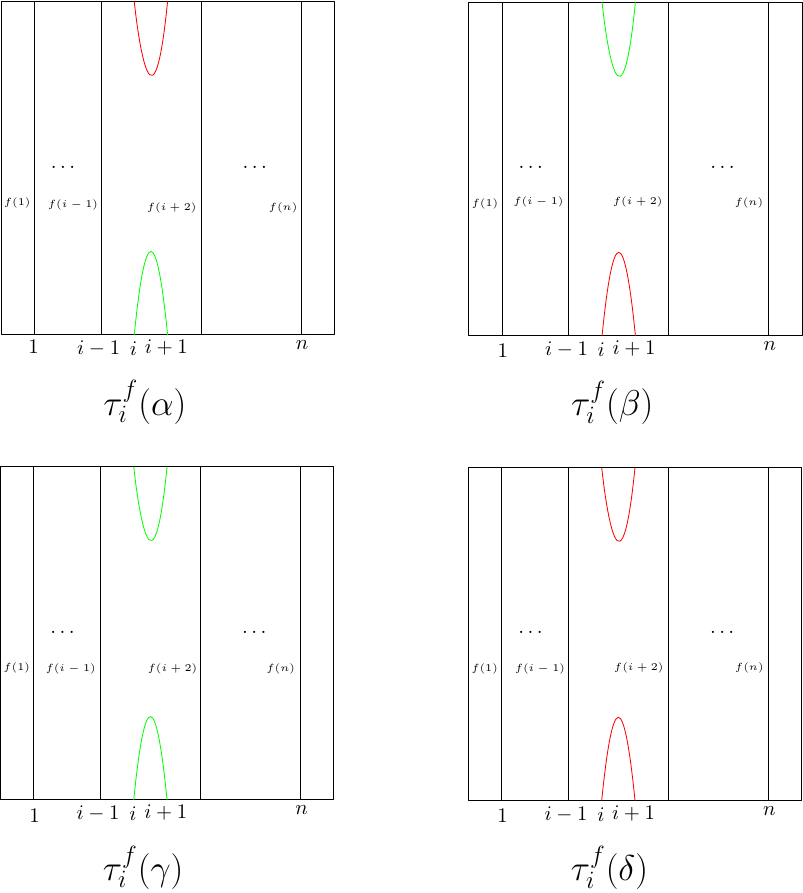}
\centering
\caption{the $i-$th strand is colored by $f(i)$ }
\label{Generators of two colored}
\end{figure}

\begin{figure}[h]
\includegraphics[width=5cm]{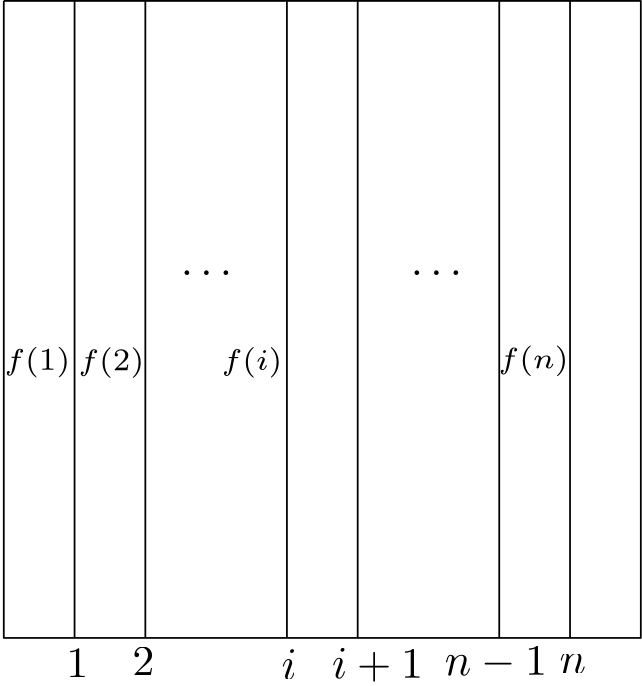}
\centering
\caption{the $i-$th strand is colored by $f(i)$ }
\label{identity}
\end{figure}
The algebra $tl_{n}^{2}$ can also be defined via generators and relations as before. The generators are described as follows. 
Given any coloring of the $(n-2)$ strands numbered $1,2, \ldots, i-1, i+2, \ldots, n$, 
\[f: [n]- \{ i, i+1 \} \to \{ g, r \},\] we define $4$ distinguished elements $ \tau_{i}^{f} (\alpha), \tau_{i}^{f} (\beta), \tau_{i}^{f} (\gamma), \tau_{i}^{f} (\delta) $. They are represented diagrammatically in Figure \ref{Generators of two colored}.  The algebra $tl_{n}^{2}$ will be generated by such elements along with $ 1^{f} $ for $f \in \{g,r \}^{[n]}$. 
The element $1^{f}$ can be represented diagrammatically in Figure \ref{identity}. The algebra $tl^2_{n}$ is a unital algebra where the unit is given by \[ 1= \sum_{f \in \{r,g \}^{[n]} } 1^{f}.\]

For the parameter $\Delta=2$, there is a canonical algebra homomorphism 
\begin{align*}
    Kar: TL^{2}_{n} &\to tl^{2}_{n} \\
    Kar(\tau_{i}) &:= \sum_{f \in \{g,r \}^{[n]-\{ i, i+1 \}} } \left( \tau_{i}^{f}(\alpha) + \tau_{i}^{f}(\beta) + \tau_{i}^{f}(\gamma) + \tau_{i}^{f}(\delta) \right) \\
    Kar(1) &:= \sum_{f \in \{g,r \}^{[n]} } 1^{f} . 
\end{align*} 
This algebra homomorphism $Kar$ embeds $TL^{2}_{n} \hookrightarrow tl^{2}_{n}$. Also, note that the homomorphism $Kar$ is a unital algebra homomorphism.  
\subsubsection{An explicit basis for $tl^{2}_{n}$ } 
An explicit basis of $tl^{2}_{n}$ is given by the collection of ordered pairs, $\mathscr{B} \subset tl^{2}_{n}$ defined by 
\[ \mathscr{B} := \{ (\tau, f): \tau  \text{ is a basis of  } TL_{2}^{\Delta} \text{ and } f \in \{g, r \} ^{[n]} \}.  \]
Here, we are assuming that there is a canonical way to number the arcs of $\tau$ and we are coloring the $i-$th arc of $\tau$ by the color $f(i)$. 
Thus, we have \[ dim_{\CC} \left(tl^{2}_{n} \right)= 2^{n} \cdot C_{n}. \]

\begin{figure}[h]
\includegraphics[width=9cm]{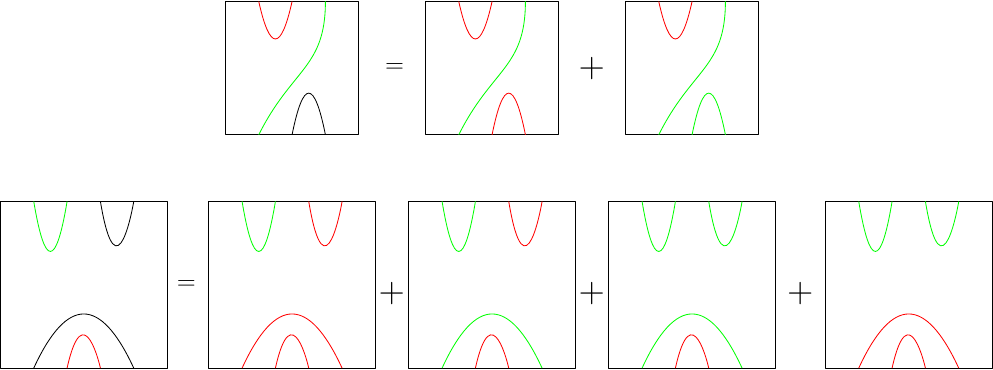}
\centering
\caption{the diagrams are living inside $tl_{3}^{2}$ and $tl_{3}^{3}$ respectively } 
\label{Convention_1}
\end{figure}

\begin{figure}[h]
\includegraphics[width=9cm]{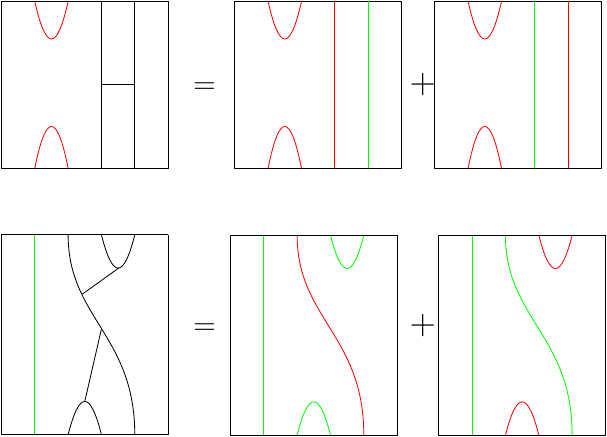}
\centering
\caption{the diagrams are living inside $tl_{3}^{3}$  } 
\label{Convention_2}
\end{figure}
\subsubsection{Diagrammatic convention} 
With the aid of the homomorphism $Kar$, we introduce several diagrammatic conventions that considerably simplify the construction of diagrams throughout the remainder of this work.
\begin{itemize}
    \item When an arc (or collection of arcs) of a diagram in $tl^{2}_{n}$ is uncolored, we shall mean that the arc (or the collection of arcs) is colored in all possible ways and we take the sum of those elements in $tl^{2}_{n}$. For example, see Figure \ref{Convention_1}.  
    \item When two uncolored arcs of a diagram in $tl^{2}_{n}$ are connected by an external edge, we shall mean that the concerned arcs are colored oppositely and we take the sum of those elements in $tl^{2}_{n}$. For example, see Figure \ref{Convention_2}.
\end{itemize}
With these diagrammatic conventions at our disposal the homomorphism $Kar$ is given by 
\[Kar(\tau) = \tau \]
where $\tau$ is a basis of $TL_{n}^{2}$. 
\subsection{The $\mathcal{BNM}$ ideal inside the two-colored Temperley-Lieb algebra} We shall define a specific ideal called $\mathcal{BNM}_{n}$ ideal (named after Bar-Natan and Morrison) inside $tl^{2}_{n}$ as follows. $\mathcal{BNM}_{n}$ is the two-sided ideal generated by the elements of the form 
\[ \langle \tau_{i}^{f}(\gamma)- 1^{f'}, \tau_{i}^{f}(\delta)- 1^{f''} : 1 \leq i \leq n-1 ,  f=f'= f'' , f'(i)= f'(i+1)=g \text{ and } f''(i)= f''(i+1)=r \rangle. \]

Consider the quotient \[ \widehat{ tl^{2}_{n}}:= tl^{2}_{n}/\mathcal{BNM}_{n}. \]
\begin{Remark}
    The generators of $\mathcal{BNM}_{n}$ correspond to the linearization of  Lee's differential in Karoubi envelope of the cobordism category \cite[Lemma~4.1]{MR2253455}. 
\end{Remark}
\subsection{The algebra homomorphism $\varphi$}
Now we are ready to define the homomorphism  
\[\varphi: \CC[Br_n] \to \widehat{tl^{2}_{n}}.\]
Before we write down the definition, we shall first fix some notation. 
Given a color $f: [n]-\{i, i+1 \} \to \{g,r \} $, we define two colors $\widehat{f}$, $\tilde{f}: [n] \to \{ g,r \} $ as follows. 
\begin{align*}
    &f: [n]-\{i, i+1 \} \to \{g,r \}, \widehat{f}, \tilde{f}: [n] \to \{g,r \} \\
    &\widehat{f}=f , \widehat{f}(i)= r \text{ and } \widehat{f}(i+1)= g \\
    &\tilde{f}=f, \tilde{f}(i)= g \text{ and } \tilde{f}(i+1)= r.\\
\end{align*}

The homomorphism $\varphi$ is defined on the generators $\{ \sigma_i: 1 \leq i \leq n-1 \}$ as follows. 
\[ \varphi(\sigma_i) := \sum_{f \in \{g, r\}^{[n]-\{i, i+1 \}}} \left( \tau_{i}^{f}(\alpha) +  \tau_{i}^{f}(\beta) + 1^{\widehat{f}} + 1^{\tilde{f}} \right). \label{formula} \]

\begin{Proposition}
    There exists a well-defined algebra homomorphism 
    \[ \varphi: \CC[Br_n] \to \widehat{tl^{2}_{n}}\]
    where $\varphi(\sigma_i)$ is given by the formula in \ref{formula}. 
\end{Proposition}
\begin{proof}

To verify the relation $\varphi(\sigma_i) \varphi(\sigma_{i-1}) \varphi(\sigma_{i})=\varphi(\sigma_{i-1}) \varphi(\sigma_{i}) \varphi(\sigma_{i-1})$ in $\widehat{ tl^{2}_{n}}$, it suffices to show the relation $\varphi(\sigma_2) \varphi(\sigma_{1}) \varphi(\sigma_{2})=\varphi(\sigma_{1}) \varphi(\sigma_{2}) \varphi(\sigma_{1})$ in $\widehat{ tl^{2}_{3}}$. We show it diagrammatically. 

    We proceed to verify the relation 
    \[\varphi(\sigma_2) \varphi(\sigma_{1}) \varphi(\sigma_{2})=\varphi(\sigma_{1}) \varphi(\sigma_{2}) \varphi(\sigma_{1})  \tag{$\ast$}\]

\begin{figure}[h]
\includegraphics[width=15cm]{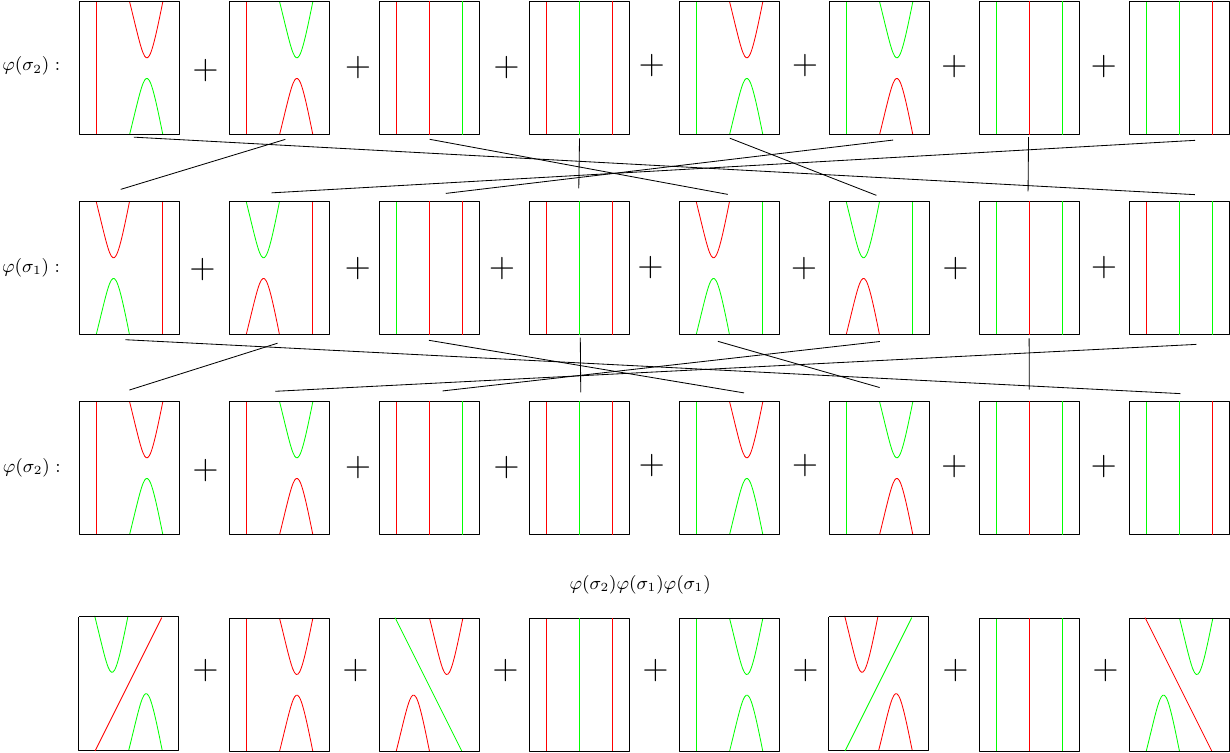}
\centering
\caption{Left-hand side of $(\ast)$ (the line segments between the diagrams indicate all non-zero multiplications) }
\label{LHS}
\end{figure}

    \begin{figure}[h]
\includegraphics[width=15cm]{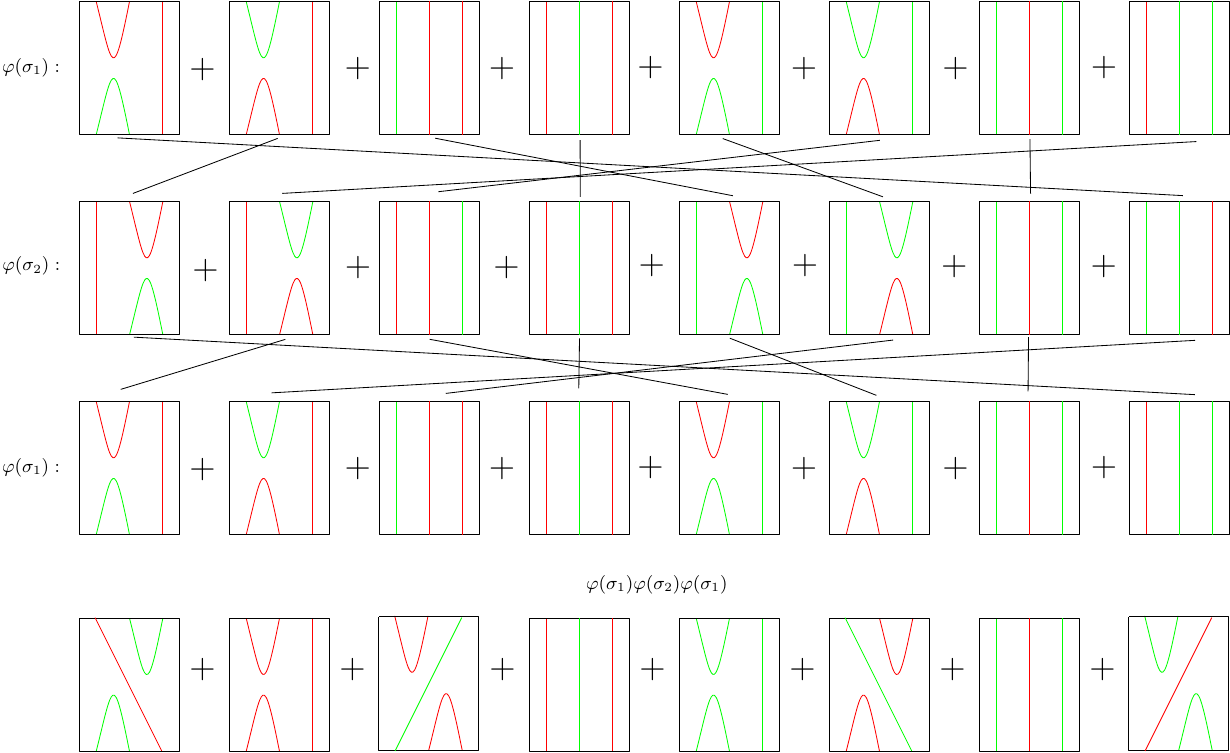}
\centering
\caption{Right-hand side of $(\ast)$ (the line segments between the diagrams indicate all non-zero multiplications) }
\label{RHS}
\end{figure}
    The left-hand side and the right-hand side are computed diagrammatically in Figure \ref{LHS} and Figure \ref{RHS} respectively.  Comparing the diagrams we see that the second and fifth terms of the left-hand side \ref{LHS} do not agree with the second and the fifth terms of the right-hand side \ref{RHS}. However, they are indeed equal in $\widehat{ tl^{2}_{3}}$. 
    The verification of the other relations in $Br_{n}$, that is 
    \[\varphi(\sigma_i) \varphi(\sigma_j)=\varphi(\sigma_j)\varphi(\sigma_i), \text{ for all } |i-j|>1\]
    is straightforward and we leave the proof to the reader. 
\end{proof}
\subsection{Trace map} 
\begin{Definition}
    Given an associative algebra $A$, a $\CC-$linear map \[tr: A \to \CC\] is called a trace map if $tr$ satisfies the condition $tr(ab)= tr(ba)$ for all $a,b \in \CC$. 
\end{Definition}
We shall be concerned with the following trace map \[tr: \CC[Br_{n}] \to \CC\] given by $tr(\beta)= 2^{\# \text{ link components of } \hat{\beta}}$, where $\hat{\beta}$ denotes the braid closure of $\beta$.  Since changing an overcrossing to an undercrossing does not affect the number of link components of $\hat{\beta}$, the map $tr$ has the following factorization 
\begin{center}
\begin{tikzcd}
\CC[Br_n] \arrow[dr, "\pi"] \arrow[rr, "tr"] & & \CC  \\  
& \CC[S_n] \arrow[ur, "\tilde{tr}"]
\end{tikzcd} 
\end{center}
The map $\pi$ is the canonical projection map. In other words, $\pi$ on the generators are given by \[\pi(\sigma_i)= (i,i+1)\] where $(i,i+1) \in S_n$ denotes the transposition that swaps $i$ with $i+1$ keeping every other elements fixed. In order to define the map $\tilde{tr}$, we first introduce $cyc(\alpha)$ for $\alpha \in  S_n$. For a permutation $\alpha \in  S_n$, $cyc(\alpha) \in \NN$ is defined by the number of cycles in its cycle decomposition (including one cycle). For $ \alpha \in S_n$, the map $\tilde{tr}$ is defined by 
\[\tilde{tr}(\alpha):= 2^{cyc(\alpha)}.\]
\subsubsection{Trace map on Temperley-Lieb algebras $TL^{2}_{2}, tl^{2}_{2}$ and $\widehat{tl^{2}_{2}}$}
There is a similar trace map \[Tr: TL_{n}^{\Delta}\to \CC\] defined by $Tr(\tau)= \Delta^{\# \text{ closed loops in } \hat{\tau}}$ where $\hat{\tau}$ is the diagram obtained from $\tau \in TL^{\Delta}_{n}$ by adding $n$ disjoint strands that connect top to bottom in the complement of $\tau$. This trace map, denoted by $Tr$, plays a fundamental role in statistical physics, operator algebra, quantum topology and combinatorics \cite{MR975085}. For example, if we set $\Delta= \left( -q^2-q^{-2} \right)$ we can retrieve Jones polynomial. Even the chromatic polynomial can be realised as trace on Temperley-Lieb algebra \cite[Example~2]{MR975085} \cite{MR2469528}.  In this paper we shall focus on the simple case $\Delta=2$.

  For $\Delta=2$, the same Trace map $Tr$ also extends to a well-defined map which we also call $Tr$ from $tl^{2}_{2}$ to $\CC$. In fact, we have the following commutative diagram. 
\begin{center}
\begin{tikzcd}
TL^{2}_{n} \arrow[dr, "Kar"] \arrow[rr, "Tr"] & & \CC  \\  
& tl^{2}_{2} \arrow[ur, "Tr"]
\end{tikzcd} 
\end{center}
In this case, following the diagrammatic convention, we attach $n-$uncolored strands in the complement of the diagram connecting the top boundary points to the bottom boundary points without introducing any crossing. More explicitly, given any basis element $(\tau, f)$ note that $Tr((\tau,f))=0$ or $1$. In other words, $Tr$ yields $0$ when there exists some $i$ such that the strands adjacent to the top and bottom $i-$th boundary points have alternative colorings.
  
  Finally, note that for each generating element in the $\mathcal{BNM}_{n}$ the trace map evaluates to $0$. More generally, given two basis elements $(\tau_k, g) \text{ and } (\tau_{l}, h)$, the trace map yields the same values on $(\tau_k, g) \cdot  \tau^{f}_{i}(\gamma) \cdot (\tau_{l}, h)$ and $(\tau_k, g) \cdot  1^{f'} \cdot (\tau_{l}, h)$ and similarly, for the other generating elements.  We have the following commutative diagram. 
\begin{center}
\begin{tikzcd}
TL^2_{n} \arrow[d, "Kar"] \arrow[rr, "Tr"] & & \CC \\
tl^{2}_{n} \arrow[rr, "\text{projection}"] \arrow[rru, "Tr"] & & \widehat{tl^{2}_{n}} \arrow[u, "Tr"]
\end{tikzcd} 
\end{center}

\begin{figure}[h]
\includegraphics[width=8cm]{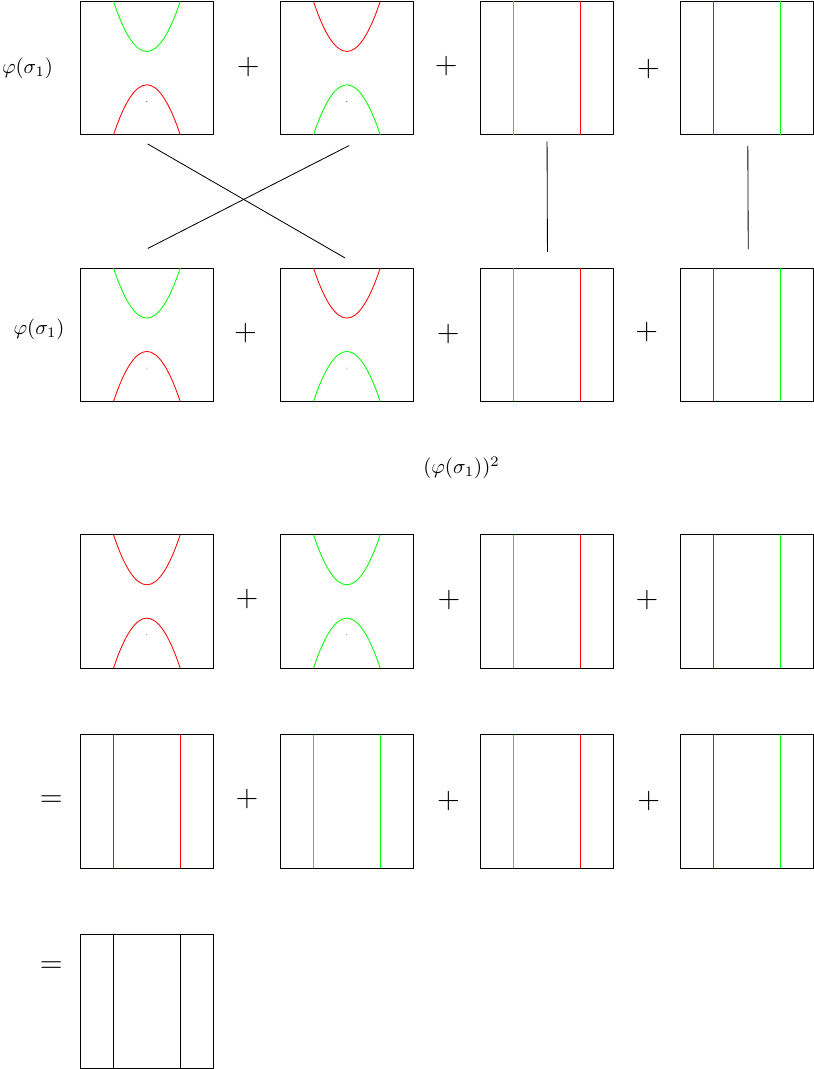}
\centering
\caption{Diagrams in $\widehat{tl^{2}_{2}}$ (the line segments between the diagrams indicate all non-zero multiplications) }
\label{square}
\end{figure}

At this moment, it is not clear why the trace map defined on $\widehat{tl^{2}_{n}}$ should be compatible with the trace map defined on $\CC[Br_{n}]$? In fact the situation is quite complicated as $\CC[Br_{n}]$ is an infinite-dimensional algebra. 
We shall leverage on the fact that the $tr: \CC[Br_{n}] \to \CC$ in fact factors through a finite-dimensional algebra $\CC[S_{n}]$. Thus, we shall prove that the following diagram commutes
\begin{center}
\begin{tikzcd}
 & \widehat{tl^{2}_{n}} \arrow[rd, "Tr"] &  \\
\CC[Br_{n}] \arrow[ru, "\varphi"] \arrow[rr, near start, "tr"] \arrow[rd,"\pi"] &  & \CC  \\
& \CC[S_n] \arrow[ur,"\tilde{tr}"] \arrow[uu, crossing over, near start, "\widehat{\varphi}"] & 
\end{tikzcd} 
\end{center}
by constructing an algebra homomorphism  
\[ \widehat{\varphi}: \CC[S_{n}] \to \widehat{tl^{2}_{n}} \]
We define $\widehat{\varphi}$ on each transposition of the form $(i, i+1)$ by the formula $\widehat{\varphi}((i,i+1)) := \varphi(\sigma_i)$. In order to show $\widehat{\varphi}$ is well-defined we need to verify the identity 
\[ \left( \varphi(\sigma_i) \right)^2 = 1 \in \widehat{tl^{2}_{n}}. \]
We shall verify this diagrammatically on $\widehat{tl^{2}_{2}}$ in Figure \ref{square}. The first equality is obtained by the relations in $\mathcal{BNM}_2$ and the second equality follows from the convention. 
By the very definition of the map $\widehat{\varphi}$ we have the following relation 
\[ \varphi=   \widehat{\varphi}  \circ \pi.  \]

Next we proceed to argue $ \tilde{tr}= Tr \circ \widehat{\varphi}$. 
\begin{Lemma}
    The map $Tr \circ \widehat{\varphi}: \CC[S_n] \to \CC$ is a trace map. 
\end{Lemma}
\begin{proof}
    Given $\alpha, \beta \in S_{n}$ we have the following equalities 
    \begin{align*}
        Tr \circ \widehat{\varphi} \left( \alpha \cdot \beta \right) &= Tr \left( \widehat{\varphi}(\alpha) \cdot \widehat{\varphi}(\beta)\right) ...... \text{ since } \widehat{\varphi} \text{ is an algebra map }\\
        &= Tr\left( \widehat{\varphi}(\beta) \cdot \widehat{\varphi}(\alpha) \right)...... \text{ since } Tr \text{ is a trace map } \\
        &= Tr\left( \widehat{\varphi} (\beta \cdot \alpha)  \right). 
    \end{align*}
\end{proof}
   Thus, we have two trace maps  $\tilde{tr} \text{ and } Tr \circ \widehat{\varphi}$ on $\CC[S_n]$. We know that any trace map on $\CC[S_n]$ is determined by their values on its conjugacy classes. Every conjugacy in $S_n$ is determined by a partition $\lambda= (\lambda_1, \lambda_2, \ldots, \lambda_{k})$ of $n$ where $\lambda_1 \geq \lambda_2 \geq \ldots \geq \lambda_{k} \geq 1$ and $\sum_{i=1}^{k} \lambda_{i} =n$.

\begin{figure}[h]
\includegraphics[width=8cm]{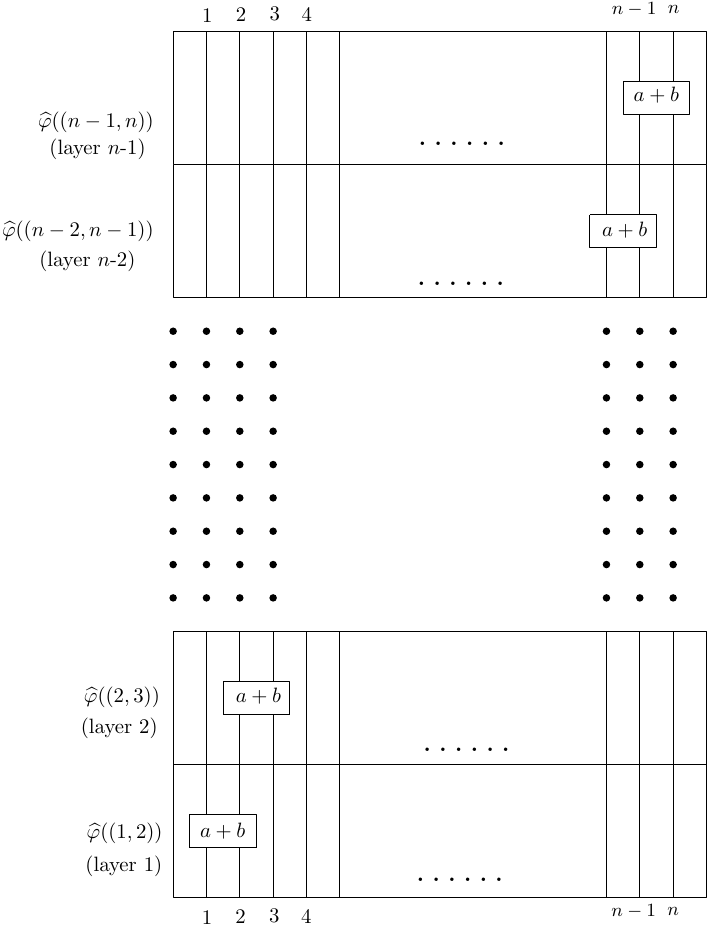}
\centering
\caption{Diagrammatic representation of $\widehat{\varphi}\left((n, n-1, \ldots, 2,1)\right)$ in $\widehat{tl^{2}_{n}}$.   }
\label{evaluation}
\end{figure}
Let $ \sigma=(n, n-1, \ldots, 2, 1) \in S_n$ be the permutation in cycle notation. In other words, the number of cycles,  $cyc(\sigma)=1$.  We shall prove that \[Tr \circ \widehat{\varphi}(\sigma)=2.\] 
\begin{Lemma} \label{3.2}
    Let $\sigma \in S_n$ denote the element $(n, n-1, \ldots, 2,1)$ in cycle notation. We have the following equality \[Tr \circ \widehat{\varphi}(\sigma)=2.\]
\end{Lemma}
\begin{proof}
     For $n=2$ we have $\phi(\sigma_1)$ in Figure \ref{square}. Clearly, the first two elements have trace $0$, and last two elements contribute $1$ each. We use $a$ to denote the sum of first two elements and $b$ to denote the sum of last two elements in  $\phi(\sigma_1)$. Thus, 
    \[ Tr(a)=0 \text{ and } Tr(b)=2. \]
    Now for general $n$, we have the following decomposition 
    \[ \sigma= (1,2)\cdot (2,3) \cdot \ldots \cdot (n-1, n)   \]
    $\widehat{\varphi}(\sigma) \in \widehat{tl^{2}_{n}} $ can be represented diagrammatically as in Figure \ref{evaluation}. Any summand that contributes non-zero in $Tr(\widehat{\varphi}(\sigma))$ must come from $b$ in each layer $i$. 
    For example, the choice of $a$ in  layer $1$ yields non-compatible coloring at the strands adjacent to vertex $1$ in top and bottom. Thus, the summand must have $b$ in layer $1$. Similarly, the choice of $a$ in layer $2$ yields non-compatible coloring at the strands adjacent to vertex $2$ in top and bottom. The argument works for all $i$. Thus, if we choose $b$ from each layer, then precisely two terms survive: $1^{f_1}$ and $1^{f_2}$. $f_1$ and $f_2$ are defined as follows. 
    \begin{align*}
        f_1,f_2: [n] & \to \{g,r \} \\
      f_1(i)=   \begin{cases}
            g, \text{ when } i \text{ is even } \\
            r , \text{ otherwise }
            \end{cases}    &\text{ and }     f_2(i)=   \begin{cases}
            r, \text{ when } i \text{ is even } \\
            g , \text{ otherwise }
            \end{cases}   
    \end{align*}
 Since $Tr(1^{f_1})= Tr(1^{f_2}) = 1$, we have the conclusion of the lemma.   
\end{proof}
As the trace map is invariant under conjugation we immediately have the following corollary. 
\begin{Corollary}
    If $\alpha \in S_n$ is an element such that the cycle length, $cyc(\alpha)=1$, then \[ Tr \circ \widehat{\varphi}(\alpha)=2. \]
\end{Corollary}
The proof of Lemma \ref{3.2} is very interesting. We not only prove that the trace equals $2$ but also identify the elements in $\widehat{tl^2_{n}}$ that contribute non-zero in the trace. We use the symbol $\mathbb{1}_{n}$ to denote the sum of those two elements. That is, 
\[ \mathbb{1}_{n}= 1^{f_1} + 1^{f^2} \in \widehat{tl^2_{n}}.  \]
Given any partition $\lambda= (\lambda_1, \lambda_2, \ldots, \lambda_k)$ of $n$ in $k$ parts, there is a canonical permutation $\sigma_{\lambda} \in S_n$ in its conjugacy class. The cycle decomposition (including $1$ cycle) of $\sigma_{\lambda}$ is defined by, 
\[\sigma_{\lambda}:= (1, 2, \ldots, \lambda_1)(\lambda_1+1, \lambda_1+2, \ldots, \lambda_1+\lambda_2) \ldots (n-\lambda_{k}+1, \ldots, n)\]
It is clear that $Tr \circ \widehat{\varphi} (\sigma_{\lambda})= 2^{k}.$
This is because, we can represent  $\widehat{\varphi} (\sigma_{\lambda})$ as a composition of $k$ layers where the layer $i$ involves only $\mathbb{1}_{\lambda_i}$. Since each of these strands are disjoint and each layer contributes $2$, we have the conclusion. 
\section{Lucas coloring of a $4-$regular planar graph} \label{Section-4}
\begin{figure}[h]
\includegraphics[width=10cm]{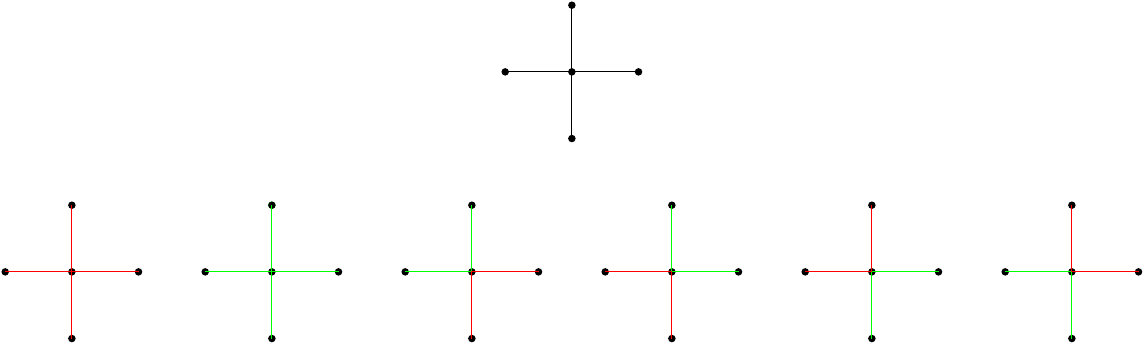}
\centering
\caption{Coloring scheme for Lucas color.  }
\label{lucas}
\end{figure}

Given a $4-$regular planar graph $G$, a Lucas coloring is an edge coloring by the colors green and red such that locally around each vertex it looks like one of the colorings in  Figure \ref{lucas}. We shall use the notation $Luc(G)$ to denote the collection of Lucas colorings of $G$. Using the notations and symbols introduced in the earlier section we can rewrite $Luc(G)$ as follows. 
\[ Luc(G) := \{ f \in \{r,g \}^{E(G)}: f \text{ is a Lucas coloring } \}. \]

\begin{figure}[h]
\includegraphics[width=8cm]{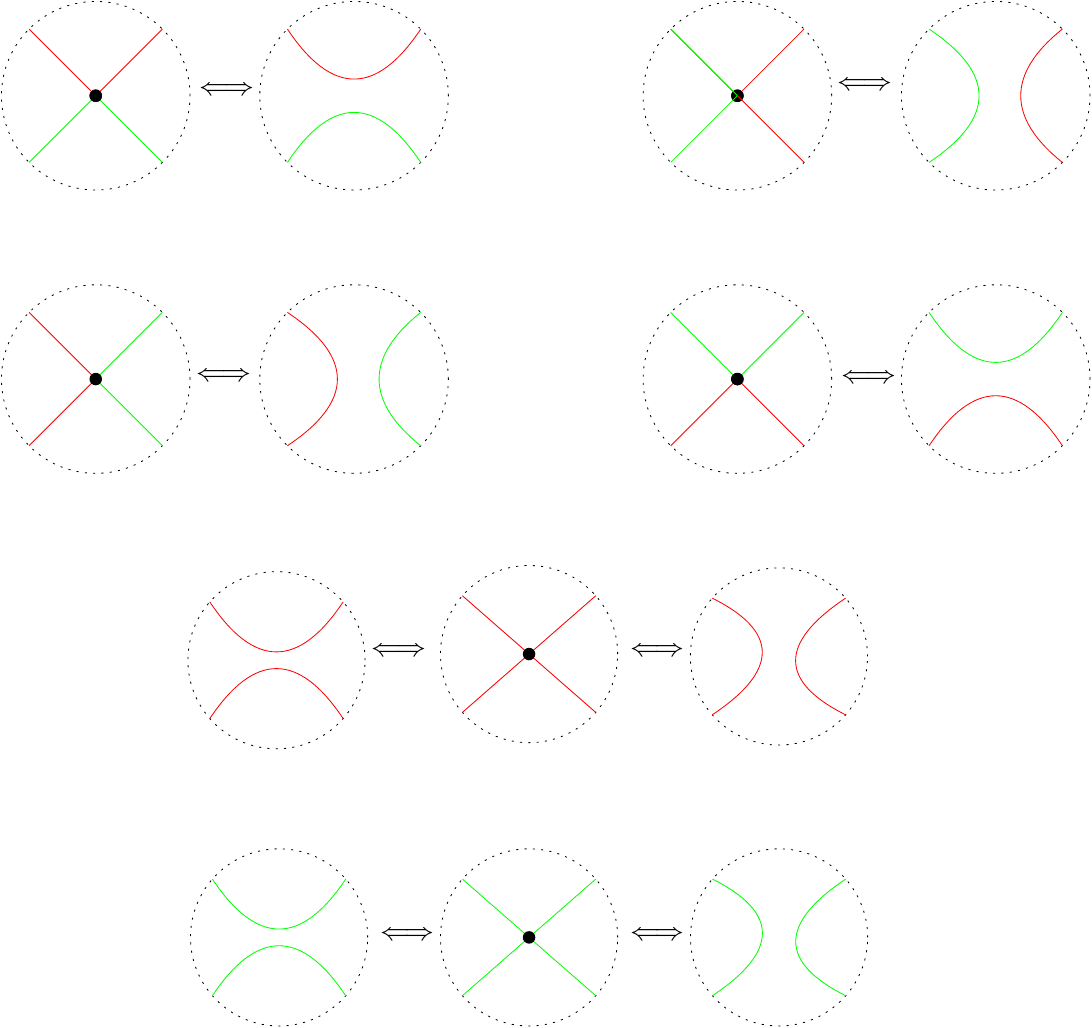}
\centering
\caption{Smoothening the edges at a vertex}
\label{smoothen}
\end{figure}

Given a Lucas coloring $f \in Luc(G)$ of $G$, we can get rid of the vertices by connecting the edges that share the same colors. The resulting diagram is a collection of colored simple closed curves. We call this process "smoothening of $G$." For example, see Figure \ref{smoothen}. The choice of smoothening a vertex is well-defined except for the cases where all the incident edges are monochromatic. However if we treat the diagram in $\widehat{tl^2_{2}}$, then each Lucas coloring defines a unique element in $\widehat{tl^2_{2}}$. 

\label{link} Given a $4-$regular planar graph $G$, let $link(G)$ be a link diagram obtained from $G$ by substituting a vertex with a crossing. Note that $link(G)$ is not a unique link diagram associated with $G$ since we do not specify which crossing to choose at each vertex. Let $\widehat{Luc(G)} \subset Luc(G)$ be the subcollection of Lucas colorings such that around each vertex $v \in V(G)$ exactly two incident edges are colored green and two incident edges are colored red. By the results in the previous section we have the following lemma. 
\begin{Lemma}
  The cardinality  of $\widehat{Luc(G)}$ is $2^{ \# \text{ link components of } link(G)}$. 
\end{Lemma}

In fact we also get the exact enumeration of $Luc(G)$ as follows. Given a $4-$regular planar graph $G$ with $n$ vertices, let $D(G)$ denote the collection of $3^{n}$ link diagrams defined by changing the local neighborhood of each vertex $v$ either by a smoothening (there are two possible smoothenings) or a crossing. 
\begin{figure}[h]
\includegraphics[width=10cm]{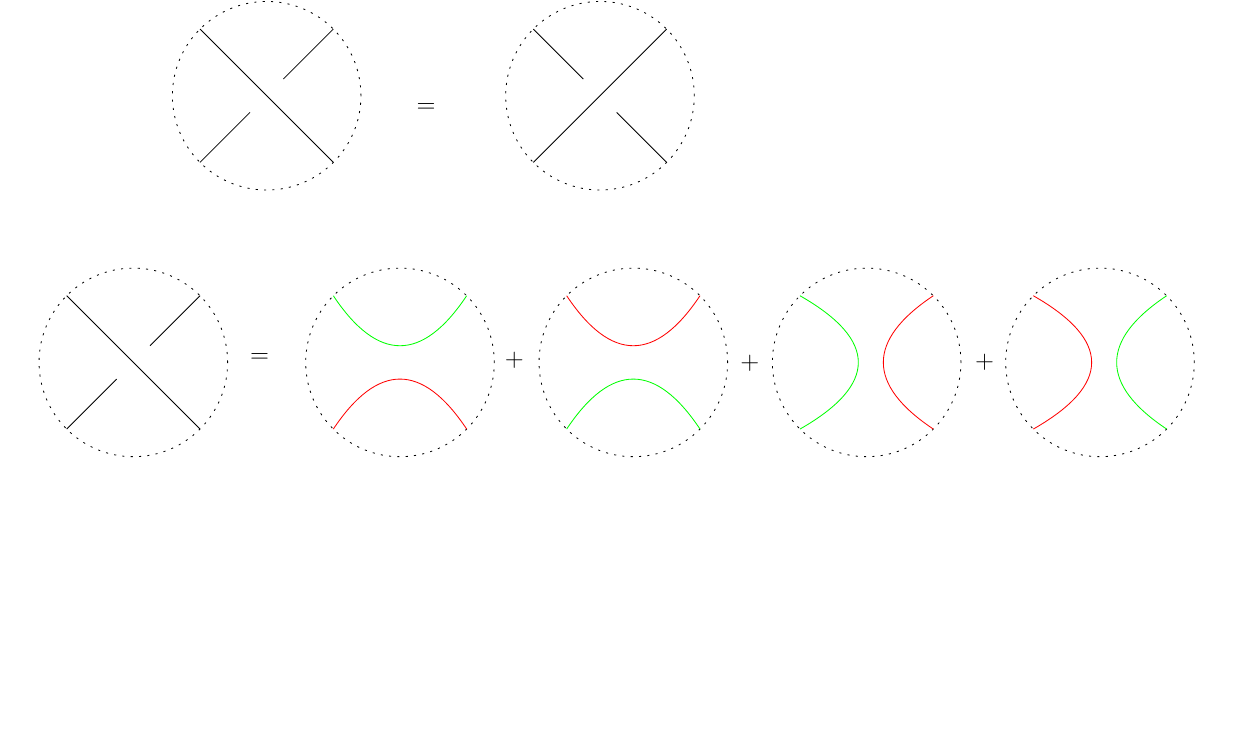}
\centering
\caption{Skein relations}
\label{Skein1}
\end{figure}

\begin{figure}[h]
\includegraphics[width=10cm]{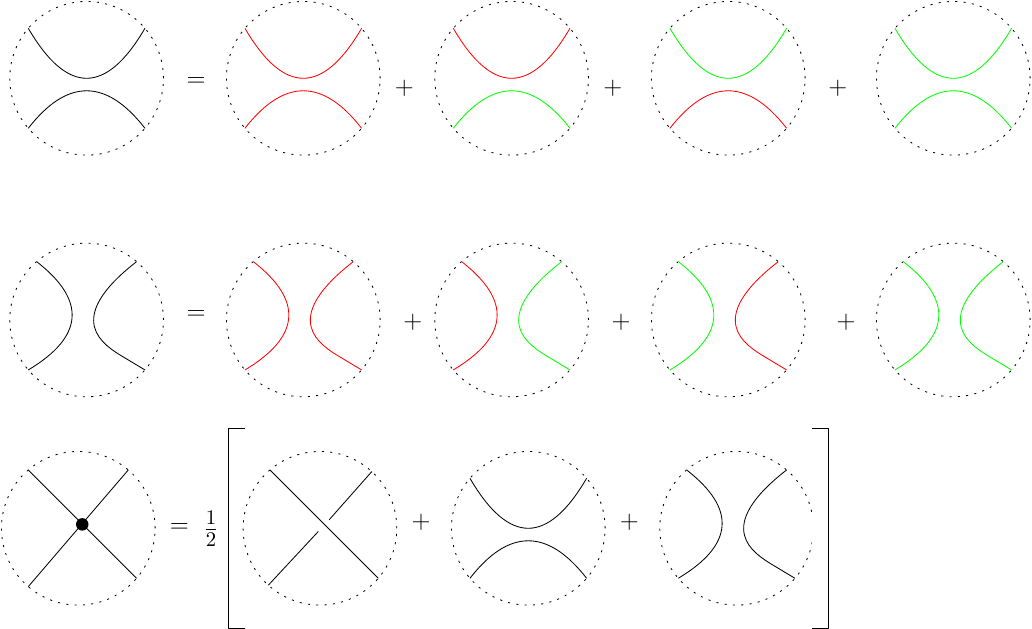}
\centering
\caption{More skein relations}
\label{Skein2}
\end{figure}
\begin{Proposition}
 The enumeration of Lucas colorings  of $G$ is given by 
    \[ |Luc(G)| = \frac{1}{2^n} \left( \sum_{D \in D(G)}2^{ \# \text{ link components of } D } \right) \] where $n$ is the number of vertices of $G$. 
\end{Proposition}
\begin{figure}[h]
\includegraphics[width=12cm]{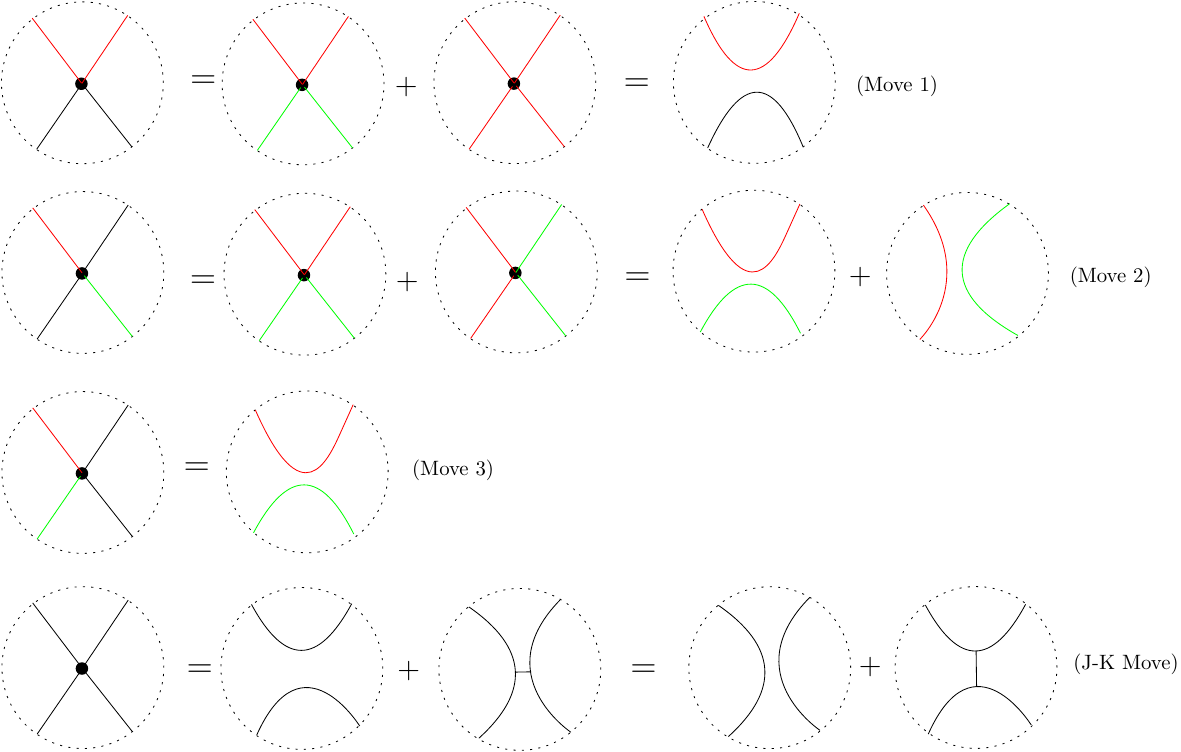}
\centering
\caption{Local moves on Lucas colorings}
\label{localmove}
\end{figure}
\begin{proof}
   We have the following skein relations in $\widehat{tl^{2}_{2}}$.
   They are listed in Figure \ref{Skein1} and Figure \ref{Skein2}. The last skein relation is obtained by noting that each local coloring scheme in the definition of Lucas coloring appears exactly twice. 

   Thus, applying this skein relation at each vertex $v \in  V(G)$ , we have the desired conclusion. 
\end{proof}

Since the enumeration problem for Lucas colorings is related to the evaluation of trace on Temperley-Lieb algebra, there are many local moves that help us to simplify the computations. 
\subsection{Local color-calculus for Lucas coloring of a graph}
\begin{itemize}
    \item Let $G$ be a disjoint union of $G_1$ and $G_2$. We have the following \[ |Luc(G)|= |Luc(G_1)| \cdot |Luc(G_2)|.\]
    \item We can eliminate a simple closed curve C by multiplying the diagram by 2. That is, 
    \[ |Luc(G \sqcup C)|= 2 \cdot Luc(G). \]
    \item Similarly, if $C$ is colored closed curve then we can delete it from rest of the diagram $G$. 
    \item We define three local moves$-$Moves $1-3$-and the $J-K$ move (named after Jones and Kauffman) as in \ref{localmove}. 
\end{itemize}
\section{Interlace polynomial} \label{Section 5}
In this section, we discuss some key results concerning the interlace polynomial. Originally, the interlace polynomial was defined by Arratia, Bollobás and Sorkin \cite{MR2096815}, \cite{MR2099142} to understand the following questions of a $2-$in, $2-$out directed graph $D$ \cite[Chapter 9.2]{MR2339282}
\begin{enumerate}
    \item What is the number $e(D)$ of (oriented) Eulerian cycles in $D$? 
    \item More generally, what is the number $e_{k}(D)$ of decomposing $D$ into $k$ disjoint (oriented)Eulerian cycles? So, $e_{1}(D)= e(D)$. 
    \item How large can $m$ be such that $e_{m}(D)>0$ ? 
    \item Among all $2-$in, $2-$out directed graphs, what is the maximum value of $e(D)$ and the minimum value of $e(D)$?  
\end{enumerate}
Traldi \cite{MR2995724} extended the construction of the interlace polynomial of a $2-$in, $2-$out directed graph to arbitrary $4-$regular graphs. In this paper we shall be concerned with Traldi's generalization of the interlace polynomial to any $4-$regular graph. 
\begin{figure}[h]
\includegraphics[width=12cm]{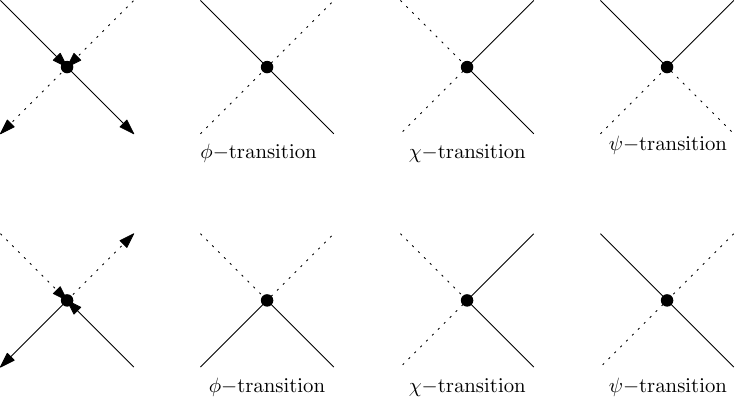}
\centering
\caption{transition labels depending on the local picture around a vertex}
\label{transition_label}
\end{figure}
\subsection{Circuit partition} \cite[Paragraph~9, Introduction]{MR2995724}
Given a $4-$regular graph $G$ and a choice of an Euler system $C$, we choose an orientation of $C$. A circuit partition, or Eulerian partition of $G$ is a partition of $E(G)$ into edge-disjoint circuits. Such a partition is determined by choosing, at each vertex $v$, one of three transitions: 
\begin{itemize}
    \item the transition that appears in the incident circuit of $C$, which we label by $\phi$ (for follow) transition. 
    \item the other transition consistent with the edge directions given by the incident circuits of $C$, which we label by $\chi$ (for cross) transition.
    \item the transition that is inconsistent with the edge directions of $C$, which we label by $\psi$ transition. 
\end{itemize}
For example, see Figure \ref{transition_label}. 
Note that $\phi, \chi$ and $\psi$ transitions do not depend on the choice of orientation of $C$.

\subsection{Circuit partition generating function} 
\begin{Definition}{\textbf{Labeled Euler system}} \cite[Definition~1]{MR2995724}
Given a $4-$regular graph $G$ and a choice of an Euler system $C$, a labeled Euler system is a trio of functions $\{ \phi_{C}, \chi_{C}, \psi_{C} \}$ mapping $V(G)$ into $\mathbb{C}$ that is 
\[ \phi_{C}, \chi_{C}, \psi_{C}: V(G) \to \mathbb{C}.  \]

\end{Definition}
Given a pair $(G,C)$, a circuit partition $P$ is a partition of $V(G)$ into three classes $ V(G)= \phi(P,C) \cup \chi(P,C) \cup \psi(P,C)$. By abuse of notation we shall use the symbol $P$ to describe the diagram obtained by taking $\phi$ transitions on the vertices of $\phi(P,C)$, $\chi$ transitions on the vertices of $\chi(P,C)$ and $\psi$ transitions on the vertices of $\psi(P,C)$. Let $|P|$ denote the number of connected components of the diagram $P$. 
\begin{Definition}{\textbf{Circuit partition generating function:}} \cite[Definition~4]{MR2995724}
Given a labeled Euler system of $(G,C)$, the labeled circuit partition generating function is given by the formula 
\[ \pi(G,C) := \sum_{P \in \mathscr{P}(G)} \left( \prod_{v \in \phi(P,C) }\phi_{C}(v)   \right)\left( \prod_{v \in \chi(P,C) }\chi_{C}(v)   \right) \left( \prod_{v \in \psi(P,C) }\psi_{C}(v)\right) y^{|P|- c(G)}, \]
    where $y$ is a variable and $c(G)$ denotes the number of connected components. 
\end{Definition}

\subsubsection{An example of circuit partition generating function}
\begin{figure}[h]
\includegraphics[width=12cm]{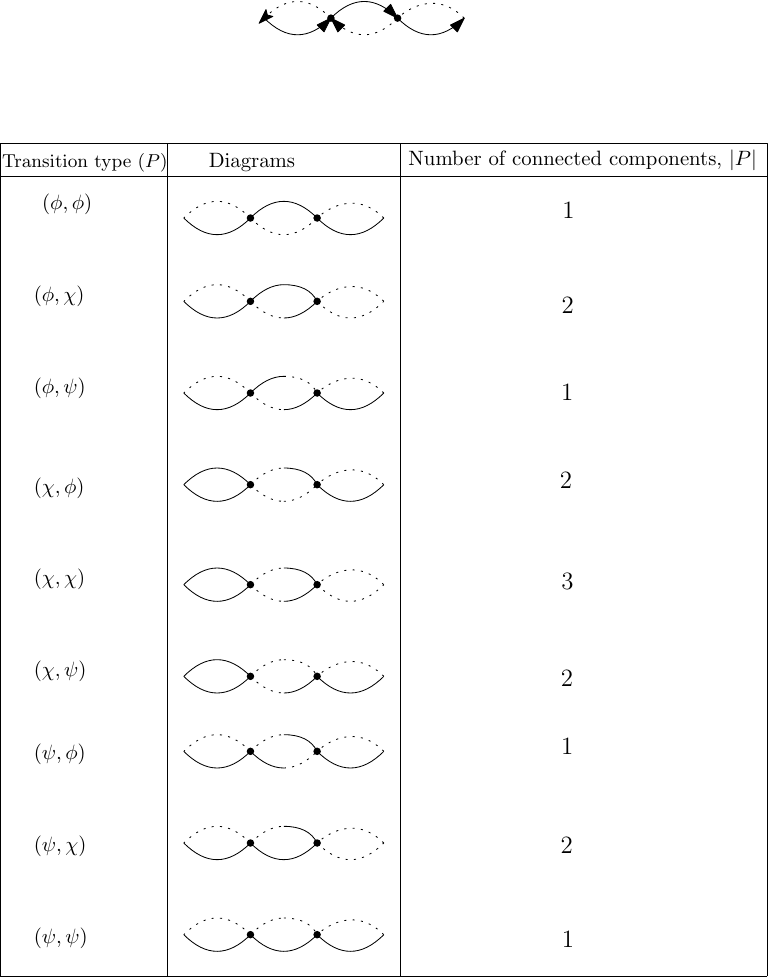}
\centering
\caption{An example of circuit partition generating function where we have ordered the vertices from left to right.}
\label{Computation.1}
\end{figure}

For the Eulerian system given by Figure \ref{Computation.1}, if we choose the labeled Euler system by the following functions 
\[\phi_{C}, \chi_{C}, \psi_{C} \equiv 1 \]
where $1$ denotes the constant functions sending each vertex to $1$. Then, 
\[\pi(G,C)= \frac{1}{y} \left( y+ y^2 +y + y^2 + y^3 + y^2 + y+y^2+y \right)= y^2+ 4y+ 4. \]

\subsection{Interlace polynomial of a simple graph}
\begin{Definition}{\textbf{Labeled graph}} \cite[Definition~7]{MR2995724}
    A simple graph $G$ is called labeled if there exists a trio of functions $ \{ \phi_{G}, \chi_{G}, \psi_{G} \}$ mapping $V(G)$ into $\mathbb{C}$ that is 
    \[\phi_{G}, \chi_{G}, \psi_{G}: V(G) \to \mathbb{C}. \]
\end{Definition}
\begin{Definition}{\textbf{Labeled partition}} \cite[Definition~10]{MR2995724}
    A labeled partition of a labeled simple graph $G$ is a partition $P$ of $V(G)$ into disjoint subsets, 
    \[ V(G)= \phi(P) \cup \chi(P) \cup \psi(P)\] 
   The set of all labeled partitions is denoted by the symbol $\mathcal{P}(G)$. 
\end{Definition}

\begin{Definition}{\textbf{Loop full subgraph}} \cite[Definition~12]{MR2995724}
    For each $P \in \mathcal{P}(G)$ a labeled partition of a simple graph $G$, define a graph $G_{P}$ obtained from $G$ by deleting all the vertices of $\phi(P)$ and attaching a loop at every vertex in  $\psi(P)$. We call it the loop full subgraph associated with the labeled partition $ P \in \mathcal{P}(G)$. 
\end{Definition}
\begin{Definition}{\textbf{Labeled interlace polynomial}} \cite[Definition~14]{MR2995724} Let $G$ be a labeled simple graph and let $y$ be a variable. The labeled interlace polynomial of $G$ is the polynomial invariant of $G$ given by the following formula 
\[ Q(G):= \sum_{P \in \mathcal{P}(G)} \left( \prod_{v\in \phi(P)} \phi_{G}(v) \right) \left( \prod_{v\in \chi(P)} \chi_{G}(v) \right) \left( \prod_{v\in \psi(P)} \psi_{G}(v) \right) y^{ \nu(G_{P})}.  \]
For the empty graph $\varphi$, we set the $GF(2)$ nullity to be $\nu(\varphi)= 0$. 
\end{Definition}

\subsubsection{An example of labeled interlace polynomial}

\begin{figure}[h]
\includegraphics[width=14cm]{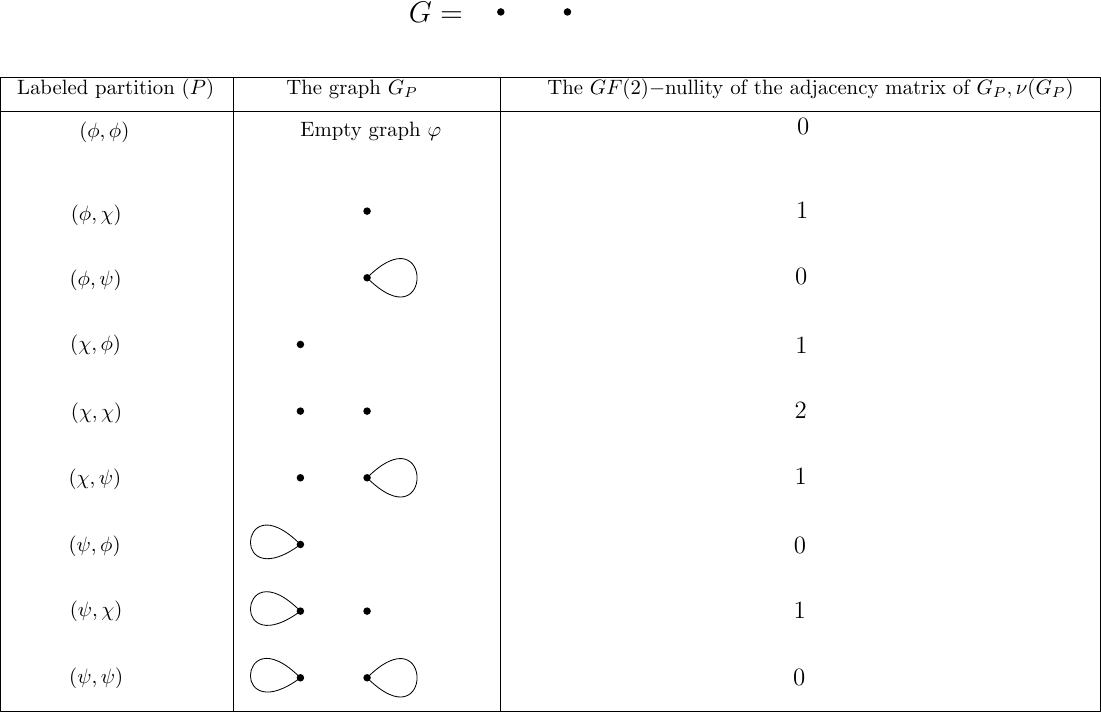}
\centering
\caption{An example of loop full subgraphs of $G$ and their associated $GF(2)-$nullity}
\label{Computation.2}
\end{figure}

The graph $G$ in Figure \ref{Computation.2} consists of two vertices and no edges between them. The label on the first column indicates the labeled partition. As before, we choose 
\[\phi_{G}, \chi_{G}, \psi_{G} \equiv 1.\]
The interlace polynomial of $G$ is given by 
\[Q(G)=(1+y+1+y+y^2+y+1+y+1)= y^2+ 4y+4.\]

The next two subsections are devoted to understanding how the circuit partition generating function is related to the interlace polynomial. 
\subsection{The circle graph and the interlace graph associated with an Euler circuit} 
Let $F$ be a $4-$regular graph and let $C$ be an Euler system. Without loss of generality, we may assume that 
$V(F)= [n]$. Now $C$ can be represented by a cyclic word $w(C)= a_1a_2 \ldots a_{2n}$ where each letter $i \in [n]$ appears exactly twice.  We say $i$ is interlaced to $j$ with respect to $C$ if and only if the word $w(C)$ has a representation 
\[ w(C)= i w_1 j w_2 i w_3 j w_4 \] where $w_{i}$ may be empty. 
There is a visual way to understand the interlacement as follows. 
\begin{Definition}{\textbf{Circle graph associated with $C$ }} 
   Given the cyclic word $w(C)$ associated with $C$ we mark $2n$ distinct points on a circle in the anticlockwise direction by the same letters as we trace the word $w(C)$ from left to right. Note that every letter appears exactly twice. The circle graph is the diagram obtained by connecting the two distinct points with the same labels by an arc in the interior of the circle. By perturbing the arcs if necessary we can make sure that no three arcs are concurrent. 
\end{Definition}
The key observation is that the vertices $i$ and $j$ are interlaced with respect to $C$ if and only if the arcs with endpoints $i$ and $j$ intersect in the circle graph associated with $C$. 

\begin{Definition}{\textbf{Interlace graph}} \cite[p.408]{MR2339282}
    Given a pair $(F,C)$ of a $4-$regular graph $F$ and a choice of an Euler system $C$ we define its interlace graph $I(F,C)$ as follows. 
    \begin{itemize}
        \item $V(I(F,C))= V(F)$ 
        \item two vertices $i$ and $j$ are connected by an edge in $I(F,C)$ if and only if the arcs with endpoints $i$ and $j$ intersect in the circle graph associated with $C$. 
    \end{itemize}
\end{Definition}
\subsection{Circuit-nullity formula} \cite[Paragraph~13, Introduction]{MR2995724}
Let $P$ be a circuit partition of $(F,C)$ and $G= I(F,C)$ denotes the interlace graph associated with the Euler system $C$. $G_{P}$ denotes the loop full subgraph associated with $P$. In other words, $G_{P}$ is obtained from $G$ by deleting each vertex at which $P$ involves the $\phi$ transition, and attaching a loop at each vertex where $P$ involves the $\psi$ transition. Then the circuit-nullity formula implies the following equality 
\[ |P|- c(F)= \nu(G_{P}).  \]
In other words the following two sets carry the same combinatorial information.  
\begin{itemize}
    \item Collection of circuit partition of $F$, $\mathscr{P}(F)$, specifying the corresponding choice of $\phi, \chi$ and $\psi$ transitions at each vertex and the number of circuits. 
    \item Collection of looped full subgraphs of the interlace graph $I(F,C)$, specifying the corresponding decision to retain, to remove or loop each vertex and the $GF(2)$ nullity of the adjacency matrix. 
\end{itemize}
\subsection{The connection between circuit partition generating function and the interlace polynomial}
\begin{Theorem} \cite[Theorem~15]{MR2995724}
    Let $F$ be a $4-$regular graph with a labeled Euler system $C$, and let $I(F,C)$ be the corresponding labeled interlace graph. Then 
    \[ \pi(F,C)= Q(I(F,C)). \]
\end{Theorem}
This is also exemplified in the computations in Figure \ref{Computation.1} and Figure \ref{Computation.2}. From here on we shall attach the variable $"y"$ in the notation of circuit partition generating function of interlace polynomial and write it as \[ \pi(F,C)(y) \text{ or } Q(G)(y). \] 
\section{Alternating sign matrices} \label{Section 6}
An alternating sign matrix (ASM) of order $n$ is an $n \times n$ matrix with entries in $\{ 0, 1, -1 \}$ such that all row sums and column sums are equal to $1$ and the non-zero entries along each row and column have alternating signs. These objects were introduced by Robbins and Rumsey in $1980$ and have garnered a lot of attention in enumerative combinatorics \cite{MR700040}. We shall use $A_{n}$ to denote the collection of ASMs of size $n \times n$.  It was conjectured by Robbins and Rumsey that the number of ASMs of order $n$ is given by the beautiful formula \[ |A_{n}|=  \prod_{i=0}^{n-1} \frac{(3i+1)!}{(n+i)!}.\]
It was later proved by Zeilberger in \cite{MR1392498} and subsequently by Kuperberg in \cite{MR1383754} by using totally different techniques. The first few terms in the sequence look like $2, 7, 42, 429, \ldots$. Surprisingly the same sequence also appears in the enumeration of descending plane partitions (DPP) \cite{MR588196} \cite{MR652647} and totally symmetric self complementary plane partitions (TSSCPP) \cite{MR847558}. However, no bijections between these combinatorial objects have been found so far. Stanley suggested the study of symmetric classes of ASMs soon after it was introduced \cite{MR927770}. 

The author found a new way to construct  ASMs using Lucas colorings of grid graphs. In this paper we shall not prove the bijection between the collection of Lucas colorings with a certain domain wall and the collection of ASMs. We refer the reader to \cite[Theorem~3]{paul2025theorylucascoloring}. However, we shall provide the algorithm to convert an ASM to a Lucas coloring and vice versa. 
\begin{figure}[h]
\includegraphics[width=12cm]{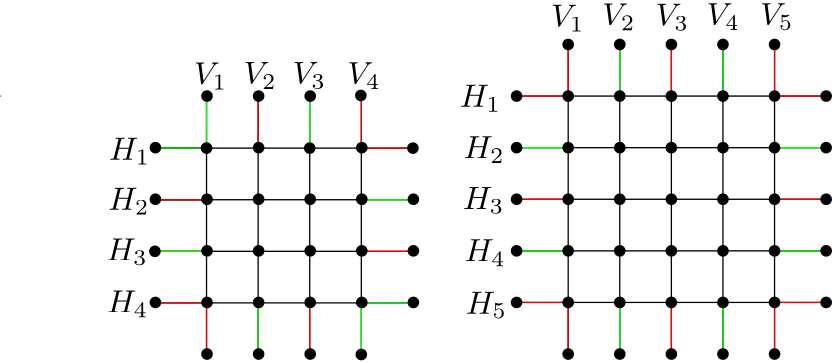}
\centering
\caption{Examples of grid graphs $G_4$ and $G_5$ with their domain wall}
\label{grid_graphs}
\end{figure}
\subsection{The grid graph $G_n$ and domain wall} 
The grid graph $G_n$ is defined by taking the $n$ horizontal line segments $\{ H_i \}_{i=1}^{n}$ and $n$ vertical line segments $\{ V_n \}_{n=1}^{n}$ such that each horizontal line segment $H_i$ intersects each vertical line segment $V_{j}$ transversely at a point. The vertex set $V(G_n)$ of $G_n$ is given by $n^2$ intersecting points along with $4n$ boundary points. The edges that are adjacent to the boundary points are called pendant edges. Thus, there are $2n$ horizontal pendant edges, $n$ on the left-hand side and $n$ on the right-hand side and $2n$ vertical pendant edges, $n$ on the top and $n$ on the bottom. 
 The domain wall is defined as follows. We shall fix a coloring on the pendant edges. The horizontal and the vertical pendant edges are colored alternatively with the stipulation that when a horizontal pendant edge and vertical pendant edge has a common neighbor they must have the same color. For example, see Figure \ref{grid_graphs}. 
\subsubsection{An algorithm to turning an ASM to Lucas coloring and vice versa} \label{algorithm} 
Given any $n \times n$ ASM $A$ and the grid graph $G_n$ with a choice of domain wall, the algorithm works as follows. The $i-$th row $R_i$ of $A$ shall determine the edge coloring of the $i-$th horizontal line segment $H_i$. Similarly, the $j-th$ column $C_j$ of $A$ shall determine the edge coloring of the $j-$th vertical line $V_{j}$. Note that, because of the domain wall the pendant edges of $H_i$ or $V_j$ have already received a coloring. The pendant edges receive the same color for odd $n$  and different colors for even $n$. Next we shall extend the color on the remaining edges of $H_i$ or $V_j$. 
\begin{itemize}
    \item As we read off the row $R_i$ (respectively column $C_j$) from left to right (respectively top to bottom), if we encounter a $0$ then we change the color of the next edge of $H_i$ (respectively $V_j$). 
    \item If we encounter a non-zero entry, then we keep the same color of the edge. 
    
\end{itemize}

Conversely, given a Lucas coloring of $G_n$ with the domain wall as described above, we can recover the ASM as follows. 
\begin{itemize}
    \item We assign $0$ to those vertices where exactly two of the incident edges are colored green and two are colored red. 
    \item Having assigned $0$ everywhere, we read off each column (or row) from top to bottom (or left to right). We alternately place $1$ and $-1$ in each empty spot of the column (or row).  
\end{itemize}
\begin{figure}[h]
\includegraphics[width=14cm]{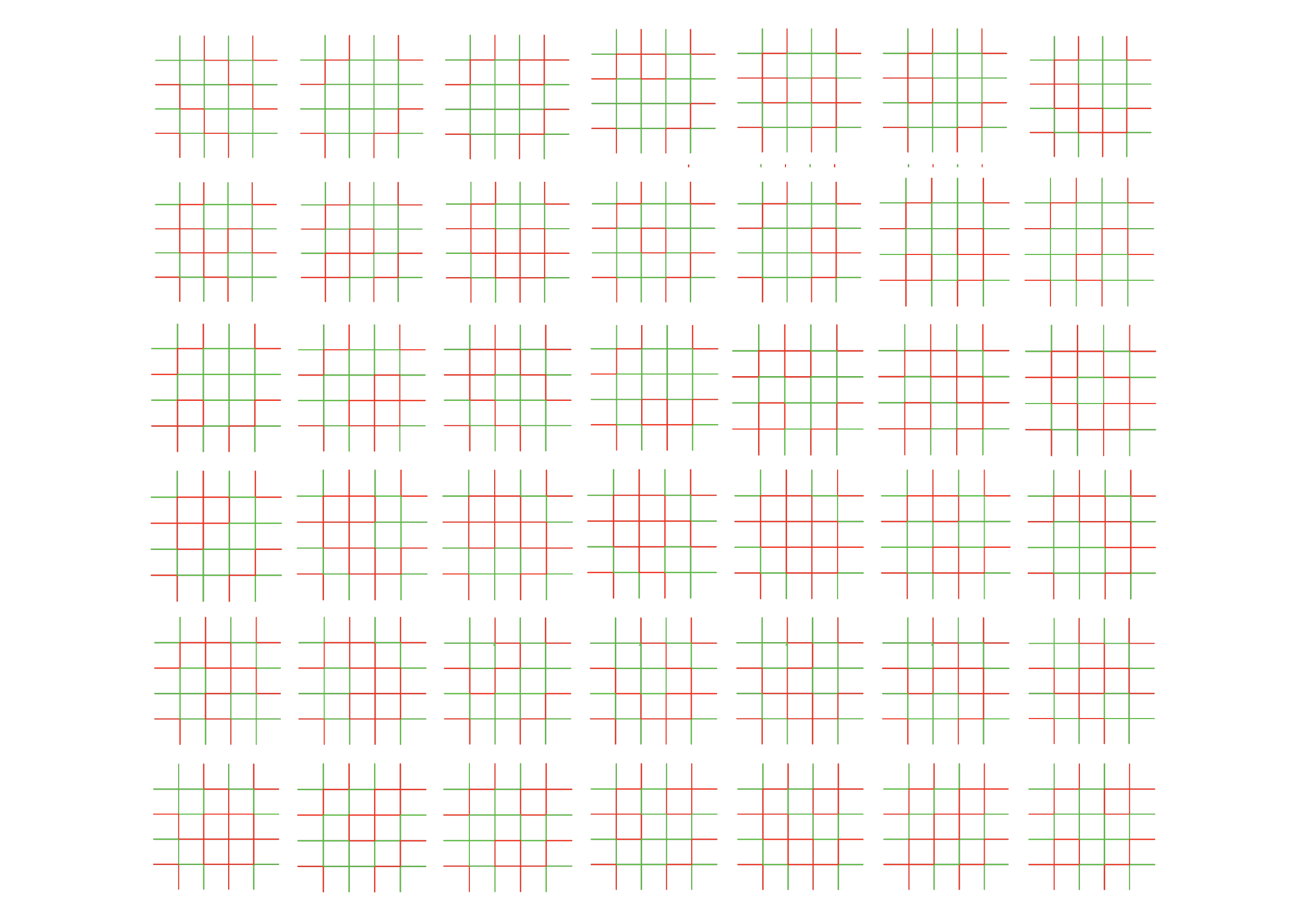}
\centering
\caption{Collection of $42$ ASMs of size $4 \times 4$ in terms their Lucas colorings }
\label{42lucas}
\end{figure}
To understand the algorithm better we have listed all $4 \times 4$ ASMs in Figure \ref{42lucas}. For example, the last picture in Figure \ref{42lucas} corresponds to the matrix 
\[
\begin{bmatrix}
    0 & 0 &0 & 1 \\
    0 & 1 & 0 & 0 \\
    0 & 0 & 1& 0 \\
    1 & 0 & 0 & 0 \\
\end{bmatrix}. 
\]
\section{Enumeration of alternating sign matrices via the interlace polynomial} \label{Section 7}

\begin{figure}[h]
\includegraphics[width=6cm]{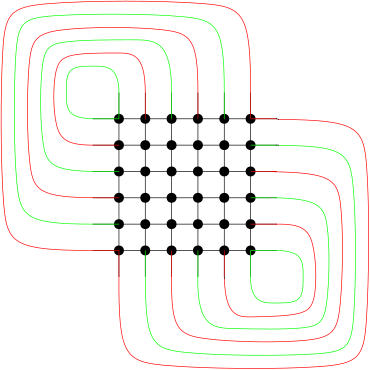}
\centering
\caption{Modified $G_n$}
\label{modified}
\end{figure}

\begin{figure}[h]
\includegraphics[width=8cm]{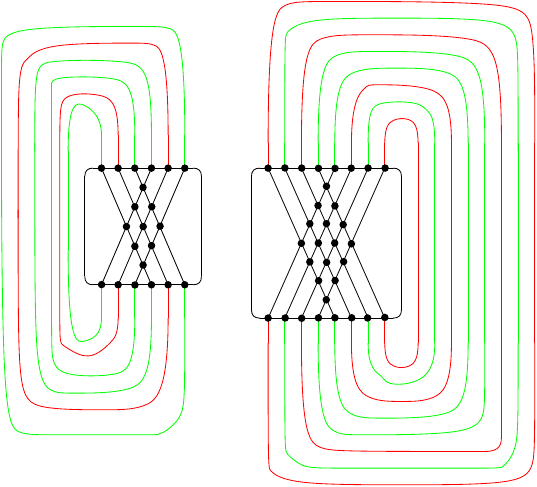}
\centering
\caption{Resulting diagram after applying Move $1$ and using TL relation for $n=5$ and $n=6$.  }
\label{move1vertexgone}
\end{figure}

In this section we shall reformulate the enumeration of ASMs in terms of a computation involving the interlace polynomial. 
Note that the grid graph $G_n$ is not $4-$regular. We connect same-colored top and left pendant edges without crossings, and likewise connect same-colored left and bottom pendant edges. Thus, we get the following Figure \ref{modified} for $n=6$. Next, we can apply Move $1$ in the four corner vertices as described in Figure \ref{localmove} and remove them from the diagram as in Figure \ref{move1vertexgone}. 

\subsection{Symmetry trick}
There is a fixed-point-free involution in the set $Luc(G)$. For a valid Lucas coloring $f \in \{ r,g \}^{E(G)}$ , swapping the colors results in another valid Lucas coloring. Thus, in Figures \ref{grid_graphs}, \ref{modified} and \ref{move1vertexgone} swapping the edge colors yield the same number of Lucas colorings. 
We shall use this observation to remove the edge colors from the picture as follows. 
\subsubsection{Symmetry-$1$}
\begin{Lemma}
    We have the following diagrammatic relation. 
\begin{center}
\begin{tikzpicture}
    \draw[green, very thick] (0,0)-- (0,-2);
    \draw[green, very thick] (1,0)-- (1,-2); 
    \node at (1.75,-1) {$+$}; 
    \node at (4,-1) {$=$};  
    \draw[red, very thick] (2.5,0)-- (2.5,-2);
    \draw[red, very thick] (3.5,0)-- (3.5,-2);

    \draw[black, very thick] (5+2.5,0).. controls (5.5+2.5,-1)..(6+2.5,0);
    \draw[black, very thick] (5+2.5,-2).. controls (5.5+2.5,-1)..(6+2.5,-2);
    \node at (6.5,-1) {$+$};
    \draw[black, very thick] (7.5-2.5,0)--(7.5-2.5,-2); 
    \draw[black, very thick] (8.5-2.5,0)--(8.5-2.5, -2);
    \node at (9.25,-1) {$-$}; 
    \node at (9.75,-1) {$\frac{1}{2} \cdot$};
    \node at (7.15,-1) {$\frac{1}{2} \cdot$};
    \node at (4.75,-1) {$\frac{1}{2} \cdot$};

    \draw[black, very thick] (10,0) .. controls (10.15,-0.55) and (10.35,-0.75) .. (10.5,-1)
                                       .. controls (10.65,-1.25) and (10.85,-1.45) .. (11,-2);
    \draw[black, very thick] (11,0) .. controls (10.85,-0.55) and (10.65,-0.75) .. (10.56,-0.92);
    \draw[black, very thick] (10.44,-1.08) .. controls (10.35,-1.25) and (10.15,-1.45) .. (10,-2);
\end{tikzpicture}
\end{center}

\end{Lemma}
\begin{proof}
    If we unravel the right-hand side using the relations in $\widehat{tl^{2}_{2}}$, then it is clear to see that the equality follows. 
\end{proof}
\subsubsection{Symmetry-$2$}
\begin{Lemma}
    Similarly, we have the following diagrammatic relation.
\begin{center}
\begin{tikzpicture}
    \draw[green, very thick] (0,0)-- (0,-2);
    \draw[red, very thick] (1,0)-- (1,-2); 
    \node at (1.75,-1) {$+$}; 
    \node at (4,-1) {$=$};  
    \draw[red, very thick] (2.5,0)-- (2.5,-2);
    \draw[green, very thick] (3.5,0)-- (3.5,-2); 
    \draw[black, very thick] (5+2.3,0).. controls (5.5+2.3,-1)..(6+2.3,0);
    \draw[black, very thick] (5+2.3,-2).. controls (5.5+2.3,-1)..(6+2.3,-2);
    \node at (6.5,-1) {$-$};
    \draw[black, very thick] (7.5-2.2,0)--(7.5-2.2,-2); 
    \draw[black, very thick] (8.5-2.2,0)--(8.5-2.2, -2);
    \node at (9.25,-1) {$+$}; 
    \node at (9.75,-1) {$\frac{1}{2} \cdot$};
    \node at (7.15,-1) {$\frac{1}{2} \cdot$};
    \node at (4.75,-1) {$\frac{1}{2} \cdot$};

    \draw[black, very thick] (10,0) .. controls (10.15,-0.55) and (10.35,-0.75) .. (10.5,-1)
                                       .. controls (10.65,-1.25) and (10.85,-1.45) .. (11,-2);
    \draw[black, very thick] (11,0) .. controls (10.85,-0.55) and (10.65,-0.75) .. (10.56,-0.92);
    \draw[black, very thick] (10.44,-1.08) .. controls (10.35,-1.25) and (10.15,-1.45) .. (10,-2);
\end{tikzpicture}
\end{center}
\end{Lemma}
We shall use the relations in Symmetry-$1$ and Symmetry-$2$ to get rid of the boundary coloring and reformulate the ASM computations purely in terms of interlace polynomial. The Symmetry-$1$ and Symmetry-$2$ can be encoded via the circuit partition generating function by suitably choosing $\phi_{C}, \chi_{C}$ and $\psi_{C}$. We shall first define the graph $F_{n}$ that is essential for the construction.

\begin{figure}[h]
\includegraphics[width=5cm]{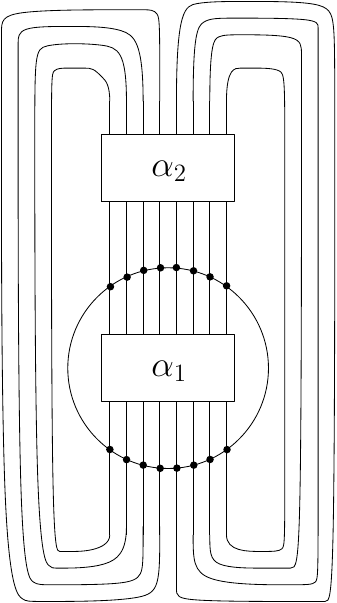}
\centering
\caption{Schematic description of the graph $F_n$.  }
\label{schematic}
\end{figure}
\begin{Definition}
    Let \[ \alpha_1:= \sigma_{n} \left( \sigma_{n-1} \sigma_{n+1} \right) \cdots (\sigma_1 \sigma_{3} \ldots \sigma_{2n-3} \sigma_{2n-1}) (\sigma_2 \sigma_{4} \ldots \sigma_{2n-4} \sigma_{2n-2}) \cdots (\sigma_{n-1} \sigma_{n+1}) \sigma_{n} \in Br_{2n} \]
    and \[ \alpha_2:= \sigma_1 \sigma_2 \cdots \sigma_{2n-2} \sigma_{2n-1} \in Br_{2n} \] be two distinguished elements in the braid group $Br_{2n}$ with $2n$ strands. Let $L_{n}$ denote the $4-$regular graph whose $link(L_{n})$ as defined in \ref{link} is the braid closure of the element $ \alpha_{1} \cdot \alpha_{2} \in Br_{2n}$. $F_{n}$ is the $4-$regular graph obtained from $L_{n}$ by inserting a circle that engulfs the element $\alpha_{1}$. Thus, the vertices of $F_n$ are given by the vertices of $L_{n}$ along with the $4n$ vertices which were created by the intersection of the circle with the braid strands. The schematic picture is given in Figure \ref{schematic}. 
    
\end{Definition}
Next, depending on whether $n$ is odd or even, we choose an Euler system $(F_{n}, C_n)$. By abuse of notation, we shall use the notation $\alpha_i$ to indicate the portion of $4-$regular graph $F_n$ given by the braid word $\alpha_{i}$. 
\begin{figure}[h]
\includegraphics[width=8cm]{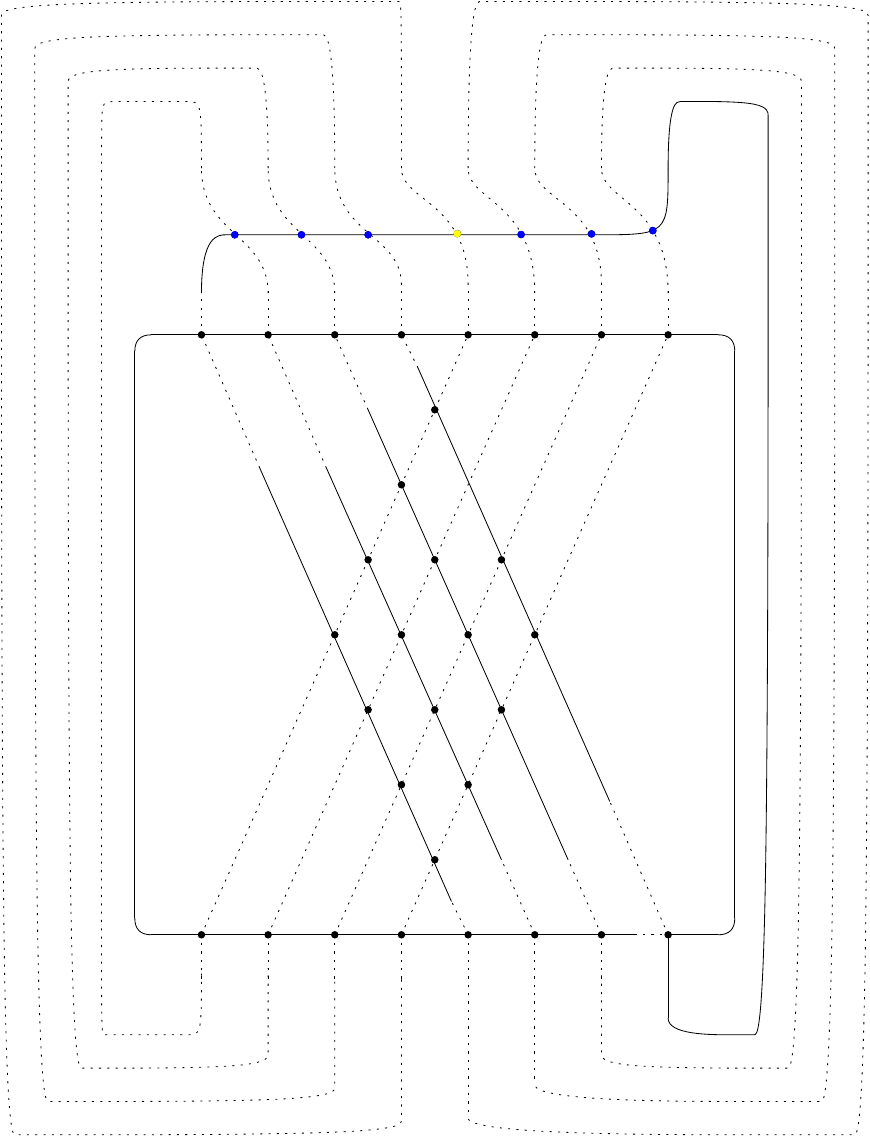}
\centering
\caption{The Euler system $C_n$ for even $n$.   }
\label{fulltwist}
\end{figure}

\begin{proof}{Proof of Theorem $1.1$}

The labeled Euler system will be slightly different depending on whether $n$ is even or odd. 
\textbf{For even $n$,}
we have drawn the Euler system $(F_n,C_n)$ for $n=6$ in Figure \ref{fulltwist}. 
We have conveniently chosen as Euler system $C_{n}$ such that the local picture around each vertex of the full twist $\alpha_2$ is the same as shown in Figure \ref{fulltwist}. Next, in order to choose the partition generating functions we color the vertices of $F_n$ with three colors.  
We color the $(2n-1)$ vertices of $\alpha_2$ in blue except for the middle one, which is colored by yellow. The rest of the vertices of $F_n$ are colored black. Now, we define $\phi_{C}, \chi_{C}$ and $\psi_{C}$ as follows. 
\begin{align*}
    \phi_{C_{n}}(v) &:= \begin{cases}
                    \frac{1}{2} \text{ if } v \text{ is colored black or blue } \\
                    -\frac{1}{2} \text{ if } v \text{ is colored yellow } 
                    \end{cases}  \\
    \chi_{C_{n}}(v)&:= \frac{1}{2} \text{ for all } v \\ 
    \psi_{C_{n}} (v) &:= \begin{cases}
        \frac{1}{2} \text{ if } v \text{ is colored black or yellow }\\
        -\frac{1}{2} \text{ if } v \text{ is colored blue}
    \end{cases} 
\end{align*}
When $n$ is even, we use $(F_n,C_n)$ to denote the Euler system constructed in Figure \ref{fulltwist}. Thus, we have the following equality 
\[ 2\cdot |A_{n}|= \pi(F_n, C_n)(2). \]

\begin{figure}[h]
\includegraphics[width=8cm]{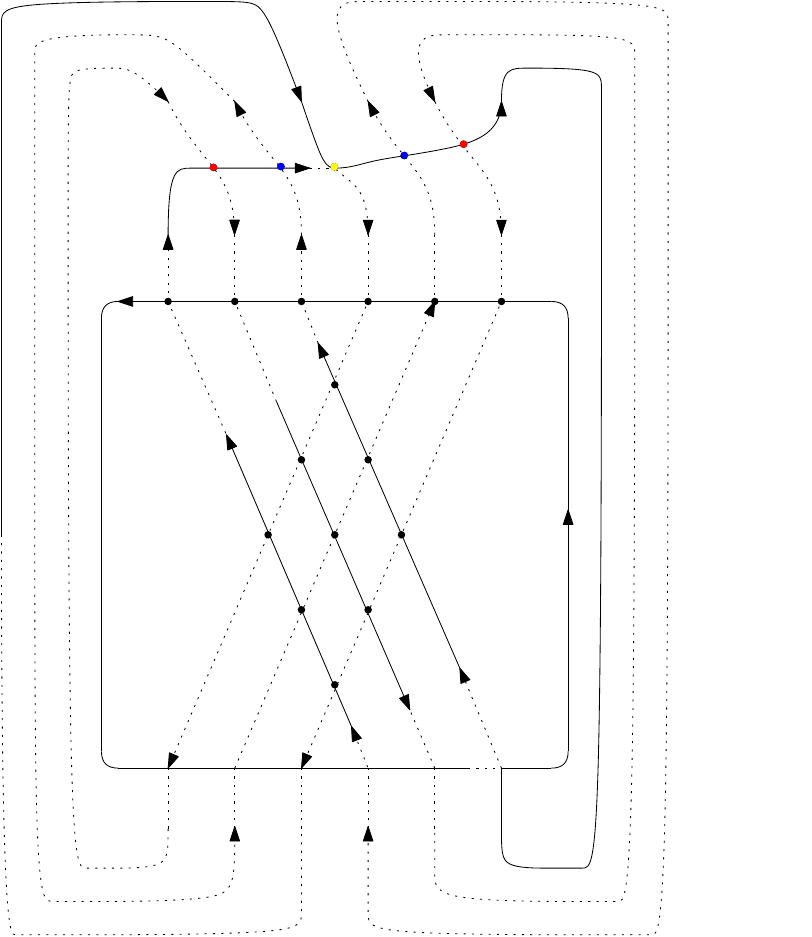}
\centering
\caption{For odd $n$, we modify the Euler system around the yellow vertex}
\label{fulltwist.1}
\end{figure}


\textbf{For odd $n$,} the situation is slightly more complicated. We shall change the local picture around the middle vertex in $\alpha_2$. 
When $n$ is odd, observe that for the Euler system $(F_n,C_n)$, around the vertices of $\alpha_2$, the non-horizontal edges have alternative orientation as in Figure \ref{fulltwist.1}. In this case, we partition the vertices into four colors: black, blue, red and yellow. 
In particular, we color the vertices of $\alpha_2$ as red, blue, red, blue, $\cdots$ ,blue, yellow ($n-$th position), blue, $\cdots$, blue, red as we read the vertices from left to right. 
Define $\phi_{C}, \chi_{C}$ and $\psi_{C}$ as follows. 
\begin{align*}
    \phi_{C_{n}}(v) &:= \begin{cases}
        \frac{1}{2} \text{ when } $v$ \text{ is colored red, blue or black}\\
        -\frac{1}{2} \text { when } $v$ \text{ is colored yellow }  
        \end{cases}\\
    \chi_{C_{n}}(v) &:= \begin{cases}
        \frac{1}{2} \text{ when } $v$ \text{ is colored  blue, yellow or black}\\
        -\frac{1}{2} \text { when } $v$ \text{ is colored red }  
    \end{cases}  \\
    \psi_{C_{n}}(v) &:= \begin{cases}
        \frac{1}{2} \text{ when } $v$ \text{ is colored red, yellow or black}\\
        -\frac{1}{2} \text { when } $v$ \text{ is colored blue }  
    \end{cases}\\
\end{align*}
When $n$ is odd, we let $(F_n,C_n)$ denote the labeled Euler system constructed in Figure \ref{fulltwist.1}. We have the following equality 
\[ 2 \cdot|A_{n}|= \pi(F_n, C_{n}) (2).  \]
\end{proof}
\section{Concluding remarks}  \label{section 8}
\subsection{Specifying $0$ in the ASM} 
\begin{figure}[h]
\includegraphics[width=10cm]{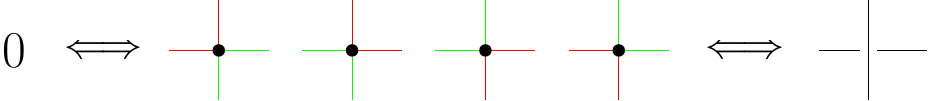}
\centering
\caption{Fixing $0$ in a ASM corresponds to changing the vertex by a crossing in $G_{n}$.}
\label{0conversion}
\end{figure}
Following the algorithm in \ref{algorithm}, it is clear that $0$ in the ASM corresponds to the last four local colors in Figure \ref{lucas}. Now using the relation in $\widehat{tl^{2}_{n}}$, all of the four local colors can be combined into a crossing. That is, we have the following Figure \ref{0conversion}. Recently, the enumeration of ASMs with a frozen corner has been studied in \cite{MR5113912}. In particular, the authors consider a refinement of ASMs in which a corner of the matrix is frozen to an $s\times s$ submatrix consisting entirely of zeros. They formulate a conjecture for this refinement in terms of contour integrals; see \cite[Conjecture 1.3]{MR5113912}.

\subsection{Understanding reduction formulas in the context of ASM} 
In \cite[Section 7]{MR2995724} Traldi provided several reduction formulas involving computations of the interlace polynomial. At this moment we do not know what those reduction formulas yield in the context of ASM enumeration. 
\begin{figure}[h]
\includegraphics[width=10cm]{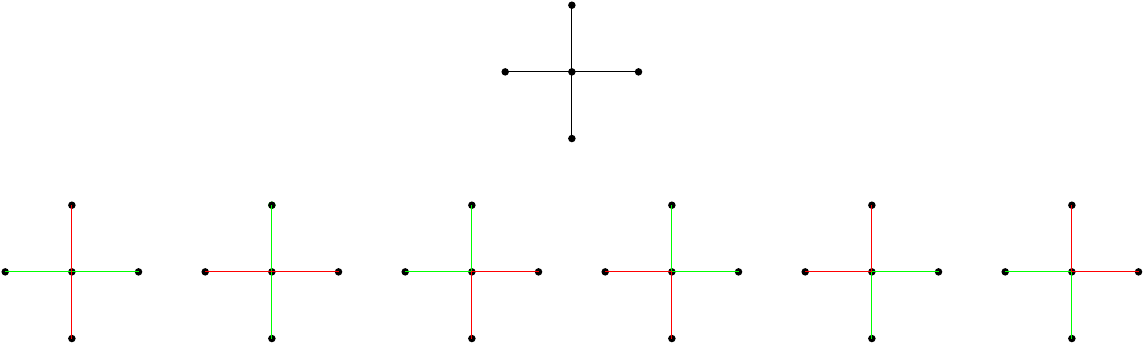}
\centering
\caption{Coloring scheme for fully packed loops.}
\label{FPL}
\end{figure}
\subsection{Razumov-Stroganov theory}
A fully packed loop (FPL) is an edge coloring of a $4$-regular planar graph using two colors, green and red, with the local coloring rule specified in Figure \ref{FPL}. Alternating sign matrices (ASMs) can also be constructed from FPL configurations on the grid graphs $G_n$ with various domain-wall boundary conditions. Each FPL configuration naturally determines a link pattern, thereby associating a link pattern to an ASM. The refinement of ASMs according to their associated link patterns is invariant under rotation. This phenomenon was conjectured by Razumov and Stroganov in \cite{MR2077318} and subsequently proved by Cantini and Sportiello in \cite{MR2771600}. Their proof is combinatorial in nature and relies heavily on understanding of Wieland's gyration for FPLs, developed in \cite{MR1773294}.
The interlace polynomial likewise admits a natural refinement according to the number of Eulerian circuits. At present, however, it is not known how this refinement is related to the Razumov--Stroganov link-pattern refinement.
\subsection{DPP and perfect matchings}
In our earlier work, we established that a certain statistic associated with the Lucas coloring is closely related to the enumeration of perfect matchings of certain trivalent graphs. In \cite{MR2259946}, Krattenthaler demonstrated that the enumeration of descending plane partitions (DPPs) can be interpreted in terms of lozenge tilings of a suitable region, which, in turn, can be reformulated as a perfect matching enumeration problem. In future work, we intend to investigate our results in the context of Krattenthaler's construction and explore the connections between these two approaches.



\newpage
\begin{thebibliography}{ABS04b}

\bibitem[ABS04a]{MR2099142}
Richard Arratia, B\'ela Bollob\'as, and Gregory~B. Sorkin.
\newblock The interlace polynomial of a graph.
\newblock {\em J. Combin. Theory Ser. B}, 92(2):199--233, 2004.

\bibitem[ABS04b]{MR2096815}
Richard Arratia, B\'ela Bollob\'as, and Gregory~B. Sorkin.
\newblock A two-variable interlace polynomial.
\newblock {\em Combinatorica}, 24(4):567--584, 2004.

\bibitem[Aig07]{MR2339282}
Martin Aigner.
\newblock {\em A course in enumeration}, volume 238 of {\em Graduate Texts in Mathematics}.
\newblock Springer, Berlin, 2007.

\bibitem[And80]{MR588196}
George~E. Andrews.
\newblock Macdonald's conjecture and descending plane partitions.
\newblock In {\em Combinatorics, representation theory and statistical methods in groups}, volume~57 of {\em Lect. Notes Pure Appl. Math.}, pages 91--106. Dekker, New York, 1980.

\bibitem[BNM06]{MR2253455}
Dror Bar-Natan and Scott Morrison.
\newblock The {K}aroubi envelope and {L}ee's degeneration of {K}hovanov homology.
\newblock {\em Algebr. Geom. Topol.}, 6:1459--1469, 2006.

\bibitem[CK02]{MR1940333}
Mihai Ciucu and Christian Krattenthaler.
\newblock Enumeration of {L}ozenge tilings of hexagons with cut-off corners.
\newblock {\em J. Combin. Theory Ser. A}, 100(2):201--231, 2002.

\bibitem[CP26]{MR5113912}
Filippo Colomo and Andrei Pronko.
\newblock Frozen-{C}orner {E}numeration of {A}lternating {S}ign {M}atrices.
\newblock {\em Electron. J. Combin.}, 33(3):P3.32, 2026.

\bibitem[CS11]{MR2771600}
Luigi Cantini and Andrea Sportiello.
\newblock Proof of the {R}azumov-{S}troganov conjecture.
\newblock {\em J. Combin. Theory Ser. A}, 118(5):1549--1574, 2011.

\bibitem[FK09]{MR2469528}
Paul Fendley and Vyacheslav Krushkal.
\newblock Tutte chromatic identities from the {T}emperley-{L}ieb algebra.
\newblock {\em Geom. Topol.}, 13(2):709--741, 2009.

\bibitem[Kau88]{MR975085}
Louis~H. Kauffman.
\newblock Statistical mechanics and the {J}ones polynomial.
\newblock In {\em Braids ({S}anta {C}ruz, {CA}, 1986)}, volume~78 of {\em Contemp. Math.}, pages 263--297. Amer. Math. Soc., Providence, RI, 1988.

\bibitem[Kho00]{MR1740682}
Mikhail Khovanov.
\newblock A categorification of the {J}ones polynomial.
\newblock {\em Duke Math. J.}, 101(3):359--426, 2000.

\bibitem[Kra06]{MR2259946}
C.~Krattenthaler.
\newblock Descending plane partitions and rhombus tilings of a hexagon with a triangular hole.
\newblock {\em European J. Combin.}, 27(7):1138--1146, 2006.

\bibitem[KT08]{MR2435235}
Christian Kassel and Vladimir Turaev.
\newblock {\em Braid groups}, volume 247 of {\em Graduate Texts in Mathematics}.
\newblock Springer, New York, 2008.
\newblock With the graphical assistance of Olivier Dodane.

\bibitem[Kup96]{MR1383754}
Greg Kuperberg.
\newblock Another proof of the alternating-sign matrix conjecture.
\newblock {\em Internat. Math. Res. Notices}, (3):139--150, 1996.

\bibitem[Lee05]{MR2173845}
Eun~Soo Lee.
\newblock An endomorphism of the {K}hovanov invariant.
\newblock {\em Adv. Math.}, 197(2):554--586, 2005.

\bibitem[MRR82]{MR652647}
W.~H. Mills, David~P. Robbins, and Howard Rumsey, Jr.
\newblock Proof of the {M}acdonald conjecture.
\newblock {\em Invent. Math.}, 66(1):73--87, 1982.

\bibitem[MRR83]{MR700040}
W.~H. Mills, David~P. Robbins, and Howard Rumsey, Jr.
\newblock Alternating sign matrices and descending plane partitions.
\newblock {\em J. Combin. Theory Ser. A}, 34(3):340--359, 1983.

\bibitem[MRR86]{MR847558}
W.~H. Mills, David~P. Robbins, and Howard Rumsey, Jr.
\newblock Self-complementary totally symmetric plane partitions.
\newblock {\em J. Combin. Theory Ser. A}, 42(2):277--292, 1986.

\bibitem[Pau25]{paul2025theorylucascoloring}
Pravakar Paul.
\newblock On the theory of lucas coloring, 2025.

\bibitem[Ras10]{MR2729272}
Jacob Rasmussen.
\newblock Khovanov homology and the slice genus.
\newblock {\em Invent. Math.}, 182(2):419--447, 2010.

\bibitem[RS04]{MR2077318}
A.~V. Razumov and Yu.\~G. Stroganov.
\newblock Combinatorial nature of the ground-state vector of the {$\rm O(1)$} loop model.
\newblock {\em Teoret. Mat. Fiz.}, 138(3):395--400, 2004.

\bibitem[Sta86]{MR927770}
Richard~P. Stanley.
\newblock A baker's dozen of conjectures concerning plane partitions.
\newblock In {\em Combinatoire \'enum\'erative ({M}ontreal, {Q}ue., 1985/{Q}uebec, {Q}ue., 1985)}, volume 1234 of {\em Lecture Notes in Math.}, pages 285--293. Springer, Berlin, 1986.

\bibitem[Tra13]{MR2995724}
Lorenzo Traldi.
\newblock On the interlace polynomials.
\newblock {\em J. Combin. Theory Ser. B}, 103(1):184--208, 2013.

\bibitem[Wie00]{MR1773294}
Benjamin Wieland.
\newblock A large dihedral symmetry of the set of alternating sign matrices.
\newblock {\em Electron. J. Combin.}, 7:Research Paper 37, 13, 2000.

\bibitem[Zei96]{MR1392498}
Doron Zeilberger.
\newblock Proof of the alternating sign matrix conjecture.
\newblock volume~3, pages Research Paper 13, approx. 84. 1996.
\newblock The Foata Festschrift.

\end{thebibliography}
\end{document}